\documentclass[11pt,reqno]{amsart}
\usepackage[T1]{fontenc}
\usepackage[utf8]{inputenc}
\usepackage{lmodern}
\usepackage{amsmath,amssymb,amsthm,mathtools,bm,mathrsfs}
\usepackage{geometry,microtype,booktabs,array,enumitem}
\usepackage{xcolor}
\usepackage[colorlinks=true,linkcolor=blue!45!black,citecolor=blue!45!black,urlcolor=blue!50!black]{hyperref}

\usepackage{tikz}
\usetikzlibrary{arrows.meta,positioning,calc}
\usepackage{pgfplots}
\pgfplotsset{compat=newest}
\usepgfplotslibrary{groupplots}

\allowdisplaybreaks
\numberwithin{equation}{section}
\newtheorem{theorem}{Theorem}[section]
\newtheorem{proposition}[theorem]{Proposition}
\newtheorem{corollary}[theorem]{Corollary}
\newtheorem{lemma}[theorem]{Lemma}
\theoremstyle{definition}
\newtheorem{example}[theorem]{Example}

\theoremstyle{remark}
\newtheorem{remark}[theorem]{Remark}
\newcommand{\NN}{\mathbb N}
\newcommand{\RR}{\mathbb R}

\newcommand{\NNz}{\mathbb N_0}
\newcommand{\one}{\boldsymbol 1}
\newcommand{\calA}{\mathcal A}
\newcommand{\calL}{\mathcal L}
\newcommand{\calD}{\mathcal D}
\newcommand{\Wr}{\operatorname{Wr}}
\newcommand{\E}{\mathbb E}
\newcommand{\Prob}{\mathbb P}
\newcommand{\dd}{\,\mathrm d}
\newcommand{\e}{\mathrm e}

\title[Optimal killing and quasi-stationarity]{Optimal Killing and Quasi-Stationarity for \\ Exceptional Hermite Diffusions}

\author{Manuel Dom\'inguez de la Iglesia}
\address{Manuel Dom\'inguez de la Iglesia, Departamento de Matem\'aticas, Universidad de C\'adiz, Spain.}
\email{manuel.dominguezdelaiglesia@uca.es}
\date{}
\begin{document}
\begin{abstract}
We study rational extensions of the Ornstein--Uhlenbeck process with killing associated with exceptional Hermite polynomials indexed by $F=\{\ell,\ell+1\}$. Writing the zeroth-order coefficient of the exceptional operator as a Rayleigh quotient of the squared Hermite
Jacobi matrix, we determine its exact extrema and show that the optimal killing shift is given by the largest zero of $H_{\ell+1}$. The resulting killed diffusion has a closed-form transition density, via the generalized Mehler formula, and its ground-state transform is the corresponding $Q$-process. Although the $L^2$ spectrum is discrete, the process admits infinitely many quasi-stationary distributions for $\ell\geq2$. We classify them completely through Wronskians of Hermite polynomials and parabolic cylinder functions, determine the explicit interval of absorption rates, and characterize their tails and moments. The principal one has Gaussian decay, while all others exhibit algebraic decay at at least one endpoint; among them is an explicit rational density.


\end{abstract}
\maketitle

\section{Introduction}

The spectral analysis of one-dimensional diffusion processes is closely related to Sturm--Liouville theory. Classical examples, including the Ornstein--Uhlenbeck (OU), Laguerre and Jacobi diffusions, have infinitesimal generators whose eigenfunctions are classical orthogonal polynomials. The introduction of a killing mechanism adds a nonpositive zeroth-order term to the generator, turning the associated transition semigroup into a sub-Markov semigroup and allowing a wider class of differential operators to be interpreted
probabilistically through the Feynman--Kac formula
\cite{Kac,ItoMcKean,KarlinTaylor}. Killed diffusions arise naturally as models of mortality and survival
\cite{WoodburyManton,AalenGjessing} and of default in credit risk \cite{Linetsky06,Linetsky07}. An early example in this direction is the OU process with quadratic killing studied by Wenocur \cite{Wenocur}. More generally, the construction of killing mechanisms associated with prescribed probability distributions has also received attention in the context of quasi-stationary Monte Carlo methods \cite{WKRS,PFJR}.

Exceptional orthogonal polynomials provide a natural
framework for investigating these connections. Unlike
classical orthogonal polynomials, exceptional families
have finitely many gaps in their degree sequences while
preserving orthogonality, completeness and the existence
of a second-order differential operator. The first
exceptional Laguerre and Jacobi systems were introduced
in \cite{GKM09}, and their connection with Darboux
transformations and exactly solvable quantum potentials
was established in \cite{GKM10,Quesne,OdakeSasaki}.
For the Hermite case, explicit constructions in terms
of Wronskians and the classification of regular rational
extensions of the quantum harmonic oscillator were
developed in \cite{Duran14,GGM14,Oblomkov}. The general characterization
of exceptional systems in terms of rational Darboux
transformations was subsequently established in \cite{GFGM19},
while the spectral theory of exceptional Hermite operators
is further discussed in \cite{GGM21}; see \cite{GUMLectures}
for a survey.

The probabilistic interpretation of exceptional orthogonal polynomials has been explored in several works. Chou and Ho \cite{ChouHo} and Ho \cite{Ho11} constructed generalized Rayleigh and Jacobi
processes and Fokker--Planck equations associated with exceptional polynomial systems. More recently, Kuznetsov and Yuan \cite{KY25} developed a probabilistic formulation of Darboux transformations involving diffusions with
killing and Doob transforms. In \cite{KY26}, they investigate rational extensions of the OU process associated with exceptional Hermite polynomials, obtaining explicit expressions for transition densities, fundamental solutions and Green functions. These developments are closely related to the generalized Mehler formulas for exceptional Hermite
polynomials and their Wronskians obtained in
\cite{Pupasov,KYMehler}. In contrast, the choice of the
killing shift and the long-time behavior of these diffusions conditioned on survival are not addressed in these works.

The present work takes a complementary approach.
Rather than starting with a conservative rational extension of the OU process, we retain the exceptional Hermite polynomials themselves as eigenfunctions of the infinitesimal generator and interpret their differential operator directly in terms of a diffusion with killing. To this end, we subtract a nonnegative constant from the negative exceptional differential operator so that the resulting killing rate is nonnegative on the whole real line. Since the zeroth-order coefficient is bounded, such constants exist, and the natural choice is the smallest admissible one, for which the killing rate vanishes somewhere. Any further increase of this constant only adds an independent exponential killing mechanism, which leaves the conditioned dynamics unchanged. Determining this optimal shift amounts to finding the global minimum of a rational function whose degree grows with $\ell$, a problem that is of interest in its own right within the theory of exceptional orthogonal polynomials.

Positivity properties and integral representations of Wronskians of orthogonal polynomials have a long history, going back to
Tur\'an type inequalities \cite{Szego48,KarlinSzego,DuranWr}.
Wronskian Hermite polynomials have also been investigated through
the location of their zeros \cite{FHV,KM15}, their expansions in the classical Hermite basis \cite{Grosu} and their connections with rational solutions of the fourth Painlev\'e equation
\cite{Clarkson,Masoero}. However, these results do not directly determine the global extrema of the rational zeroth-order coefficient of the associated exceptional differential operator, which depends on the Wronskian through its logarithmic
derivatives rather than through its zeros or coefficients.

In this paper, we restrict ourselves to the admissible sets
$F=\{\ell,\ell+1\}$, $\ell\geq1$, for which this optimization
problem can be solved exactly. Our first main result
(Theorem~\ref{thm:extrema}) expresses the zeroth-order
coefficient $h_{0,\ell}$ as an affine function of a Rayleigh
quotient of the square of the truncated Hermite Jacobi matrix
$J_\ell$. Combining this representation with the
Christoffel--Darboux formula and the Rayleigh--Ritz principle,
we obtain the exact global extrema of $h_{0,\ell}$:
\begin{equation*}
m_\ell=\min_{x\in\RR}h_{0,\ell}(x)=4\ell-8\xi_{\ell+1}^2,
\quad
\max_{x\in\RR}h_{0,\ell}(x)=4\ell-8\eta_{\ell+1}^2,
\end{equation*}
where $\xi_{\ell+1}$ and $\eta_{\ell+1}$ denote, respectively,
the largest zero and the smallest absolute value of the zeros
of the classical Hermite polynomial $H_{\ell+1}$. This
determines the optimal killing rate $k_\ell(x)=h_{0,\ell}(x)-m_\ell$,
which, for $\ell\geq2$, vanishes exactly at $\pm\xi_{\ell+1}$, together with its
behavior as $\ell\to\infty$. We also write $k_\ell$ as a convex
combination of the numbers $8(\xi_{\ell+1}^2-z_j^2)$, where
$z_j$ are the zeros of $H_{\ell+1}$, with weights given by the
Christoffel--Darboux kernel.

The resulting killed diffusion is a rational perturbation
of the classical OU process with a bounded, state-dependent
killing rate on the whole real line. Its transition density
admits a spectral expansion in terms of exceptional Hermite
polynomials, which can be summed in closed form using the
generalized Mehler formulas \cite{Pupasov,KYMehler,KY26}.
Moreover, its ground-state transformation recovers the
conservative rational OU diffusion of \cite{KY26}, which is
thus interpreted as the process conditioned to survive
indefinitely, known as the $Q$-process.

Our second main objective is to investigate the
quasi-stationary behavior of the killed diffusion.
General results on quasi-stationary distributions for
one-dimensional diffusions with killing can be found
in \cite{Mandl,CMSM95,SE,KS,CMS,MV,ZH}, while convergence to quasi-stationarity and the associated $Q$-process have been studied in \cite{Pinsky,CV,CVgen}. In the classical OU setting, Lladser and San Mart\'in \cite{LSM} investigated the role of heavy-tailed initial
distributions for the process absorbed at the origin.
Our model is of a different nature: there is no absorbing boundary, and the process is removed only through a bounded killing rate on the whole real line. The exceptional Hermite spectral expansion identifies a distinguished quasi-stationary
distribution associated with the ground state. We establish convergence to this distribution from every fixed initial point and, more generally, from every initial distribution with finite absolute moment of order $2\ell-2$, a moment condition whose exponent turns out to be optimal. Nevertheless, as for Brownian motion with drift and the OU process absorbed at the origin
\cite{MSM,LSM}, the discrete $L^2$ spectrum does not exhaust all possible quasi-stationary distributions, since $\pm\infty$ are natural rather than entrance boundaries \cite{CCLMMS,Littin}.

Our second main result (Theorem~\ref{thm:qsd}) provides a complete classification of these distributions. For $\ell\geq2$, we show that their absorption rates fill the interval
\begin{equation*}
(8\xi_{\ell+1}^2-4\ell,\,8\xi_{\ell+1}^2-4],
\end{equation*}
whose left endpoint is the limiting killing rate at infinity
and whose right endpoint is the lowest eigenvalue
of the negative generator. Using the fundamental solutions obtained through Darboux transformations
\cite{KY26}, we construct explicitly all the corresponding quasi-stationary densities in terms of Wronskians involving Hermite polynomials and parabolic cylinder
functions. We also determine their asymptotic behavior and give necessary and sufficient conditions for the existence of their absolute moments. In particular, the principal quasi-stationary distribution has Gaussian decay, whereas all the remaining distributions have algebraic tails at one or both ends of the real line; among them, there is an explicit rational density.

Together, these results establish a direct connection between the
zeros of classical orthogonal polynomials, the construction of
diffusions with killing, and their long-time behavior conditioned
on survival: the largest zero of $H_{\ell+1}$ determines both the
optimal killing rate and the full range of quasi-stationary
absorption rates.

The paper is organized as follows. Section~\ref{sec:extrema}
contains the Rayleigh quotient representation and the exact
extrema of $h_{0,\ell}$. Section~\ref{sec:killed} introduces the
killed diffusion and its spectral representation, and
Section~\ref{sec:Q} is devoted to the ground-state transformation,
the principal quasi-stationary distribution and the $Q$-process.
The classification of all quasi-stationary distributions is given
in Section~\ref{sec:qsd}, and we conclude with some open problems.

\section{Exceptional Hermite polynomials and optimal killing}\label{sec:extrema}

\subsection{The exceptional operator}
Let $H_n$ denote the Hermite polynomials in the physicists' normalization \cite{DLMF}, so that
\begin{equation}\label{eq:hermite}
H_n''-2xH_n'+2nH_n=0,\quad H_n'=2nH_{n-1},\quad
H_{n+1}=2xH_n-2nH_{n-1}.
\end{equation}
We use the convention $H_{-1}=0$ and write $\Wr[f_1,\ldots,f_k]=\det[f_i^{(j-1)}]_{i,j=1}^k$. For $\ell\in\NN$, set
\begin{equation}\label{eq:omega}
\Omega_\ell=\Wr[H_\ell,H_{\ell+1}],\quad
q_\ell=\frac{\Omega_\ell'}{\Omega_\ell},\quad
w_\ell(x)=\frac{\e^{-x^2}}{\Omega_\ell^2(x)}.
\end{equation}
We also set $\Omega_0=2$. The set $F=\{\ell,\ell+1\}$ is admissible in the sense of \cite{Duran14} (see also the Krein--Adler theorem \cite{Krein,Adler}). In particular, $\Omega_\ell$ is strictly positive on $\RR$ (see \eqref{eq:CD2} below for a direct proof) and has degree $2\ell$.

\begin{figure}[t]
\centering
\begin{tikzpicture}
\begin{groupplot}[
  group style={group size=3 by 1, horizontal sep=1.4cm},
  width=0.31\textwidth,
  height=0.24\textheight,
  axis lines=middle,
  xmin=-4.5, xmax=4.5,
  samples=61,
  domain=-4.5:4.5,
  xlabel={$x$},
  ylabel={$h_{0,\ell}(x)$},
  tick style={black},
  label style={font=\small},
  tick label style={font=\small},
  title style={font=\small},
  enlargelimits=false
]

\nextgroupplot[
  ymin=-5, ymax=10,
  title={$F=\{2,3\}$}
]
\addplot[blue, thick]
  {-24*(2*x^2 - 1)/(4*x^4 + 3)};

\addplot[only marks,mark=*,mark size=1.3pt,red!70!black]
 coordinates {(-1.224745,-4) (0,8) (1.224745,-4)};

\nextgroupplot[
  ymin=-18, ymax=18,
  title={$F=\{4,5\}$}
]
\addplot[blue, thick]
  {-144*(8*x^6 - 20*x^4 + 10*x^2 - 5)/(16*x^8 - 64*x^6 + 120*x^4 + 45)};

\addplot[only marks,mark=*,mark size=1.3pt,red!70!black]
 coordinates {(-2.020183,-16.649111) (-0.958572,8.649111) (0,16)
              (0.958572,8.649111) (2.020183,-16.649111)};

\nextgroupplot[
  ymin=-45, ymax=28,
  title={$F=\{7,8\}$}
]
\addplot[blue, thick]
  {-504*(64*x^12 - 832*x^10 + 3920*x^8 - 7840*x^6 + 6300*x^4 - 2100*x^2 - 525)/
   (128*x^14 - 2240*x^12 + 15456*x^10 - 48720*x^8 + 76440*x^6 - 44100*x^4 + 22050*x^2 + 11025)};

\addplot[only marks,mark=*,mark size=1.3pt,red!70!black]
 coordinates {(-2.930637,-40.709) (-1.981657,-3.416) (-1.157194,17.287)
              (-0.381187,26.838) (0.381187,26.838) (1.157194,17.287)
              (1.981657,-3.416) (2.930637,-40.709)};
              
\end{groupplot}
\end{tikzpicture}
\caption{Plots of the coefficient $h_{0,\ell}(x)$ for the exceptional Hermite sets
$F=\{\ell,\ell+1\}$ with $\ell=2,4,7$. These examples illustrate that
$h_{0,\ell}$ is bounded on $\RR$ and satisfies $h_{0,\ell}(x)\to 0$ as $|x|\to\infty$. The dots mark the points $(z_j,4\ell-8z_j^2)$, where $z_j$ are the zeros of $H_{\ell+1}$.}
\label{fig:h0examples}
\end{figure}
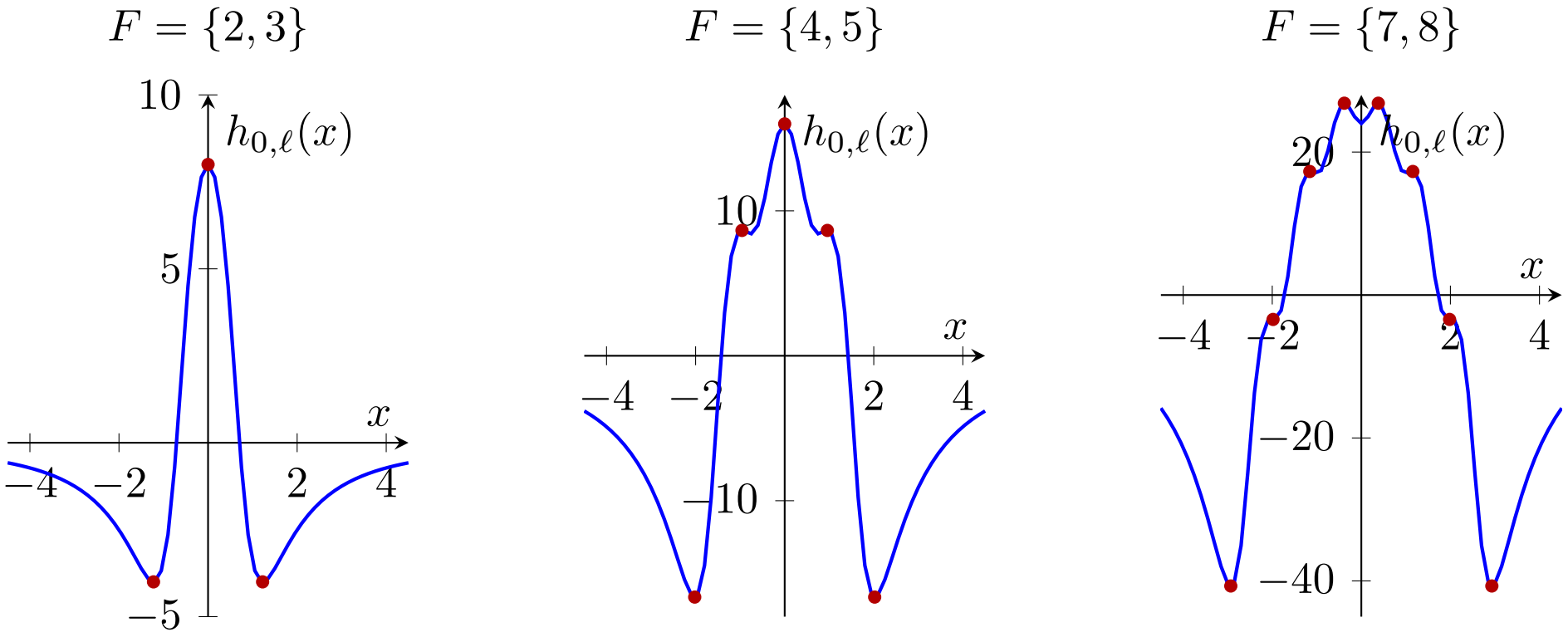

We use the classical seed index $n$ rather than the degree of the resulting exceptional polynomial. Put
\begin{equation}\label{eq:exceptional}
\mathcal I_\ell=\NNz\setminus\{\ell,\ell+1\},\quad
P_n(x)=\Wr[H_\ell,H_{\ell+1},H_n](x),\quad n\in\mathcal I_\ell.
\end{equation}
Then $\deg P_n=n+2\ell-2$. The exceptional differential operator of \cite[Theorem 5.1]{Duran14} is
\begin{equation}\label{eq:D}
\calD_\ell=-\partial_x^2+2(x+q_\ell)\partial_x+h_{0,\ell},\quad \calD_\ell P_n=2(n+2\ell-2)P_n,\quad n\in\mathcal I_\ell,
\end{equation}
where 
\begin{equation}\label{hoell}
h_{0,\ell}(x)=4\ell-2xq_\ell(x)-\frac{\Omega_\ell''(x)}{\Omega_\ell(x)}.
\end{equation}
The polynomials $P_n$, $n\in\mathcal I_\ell$, form a complete orthogonal system in $L^2_{w_\ell}(\mathbb{R})$, with squared norms
\begin{equation}\label{eq:norm}
N_n=\int_{\RR}P_n^2(x)w_\ell(x)\dd x
=\sqrt\pi\,2^{n+2}n!(n-\ell)(n-\ell-1).
\end{equation}
For the spectral setting, see \cite[Corollary 6.3 and Theorem 6.4]{Duran14} and \cite{GGM21,KY26}. Since $\Omega_\ell$ is even of degree $2\ell$, $q_\ell(x)=2\ell/x+\mathcal O(x^{-3})$ at infinity, and $h_{0,\ell}(x)=\mathcal O(x^{-2})$. In particular, $h_{0,\ell}$ is bounded on $\RR$.  Figure~\ref{fig:h0examples} displays the function $h_{0,\ell}$ for several representative values of $\ell$.

\subsection{A Rayleigh quotient and the exact extrema}
Write $p_j=H_j/\sqrt{2^j j!}$, which are orthonormal with respect
to the probability measure $\e^{-x^2}\dd x/\sqrt\pi$, and let
$\bm p(x)=(p_0(x),\ldots,p_\ell(x))^T$. The
\emph{Christoffel--Darboux kernel}
\begin{equation}\label{eq:kernel}
K_\ell(x,y)=\sum_{j=0}^{\ell}p_j(x)p_j(y)=\bm p^T(x)\bm p(y)
\end{equation}
admits the closed form
\begin{equation}\label{eq:CD0}
K_\ell(x,y)=\sqrt{\frac{\ell+1}{2}}\,
\frac{p_{\ell+1}(x)p_\ell(y)-p_\ell(x)p_{\ell+1}(y)}
{x-y}.
\end{equation}
Letting $y\to x$, we obtain its confluent form
\begin{equation}\label{eq:CD}
K_\ell(x,x)=\sqrt{\frac{\ell+1}{2}}\,
\left(p_\ell(x)p_{\ell+1}'(x)-p_\ell'(x)p_{\ell+1}(x)\right).
\end{equation}
Let $J_\ell$ be the real symmetric Jacobi matrix of dimension $\ell+1$ associated with the orthonormal Hermite polynomials, namely,
\begin{equation*}
J_\ell=
\begin{pmatrix}
0 & \sqrt{\frac{1}{2}} & 0 & \cdots & 0\\
\sqrt{\frac{1}{2}} & 0 & \sqrt{\frac{2}{2}} & \ddots & \vdots\\
0 & \sqrt{\frac{2}{2}} & 0 & \ddots & 0\\
\vdots & \ddots & \ddots & \ddots & \sqrt{\frac{\ell}{2}}\\
0 & \cdots & 0 & \sqrt{\frac{\ell}{2}} & 0
\end{pmatrix}.
\end{equation*}
It is well known that the eigenvalues of $J_\ell$ coincide with the
zeros of the Hermite polynomial $H_{\ell+1}$. We are now in a position to determine the exact range of $h_{0,\ell}$ \eqref{hoell} 
in terms of the zeros of $H_{\ell+1}$. In particular, its global minimum
provides the optimal spectral shift required to construct a diffusion
process with killing.

\begin{theorem}\label{thm:extrema}
Let $\xi_{\ell+1}$ be the largest zero of $H_{\ell+1}$ and let $\eta_{\ell+1}$ be the smallest of the absolute values of its zeros. For every $x\in\RR$,
\begin{equation}\label{eq:rayleigh}
h_{0,\ell}(x)=4\ell-8\frac{\bm p^T(x) J_\ell^2\bm p(x)}{\bm p^T(x)\bm p(x)}.
\end{equation}
Consequently,
\begin{equation}\label{eq:minmax}
\min_{x\in\RR}h_{0,\ell}(x)=4\ell-8\xi_{\ell+1}^2,
\quad
\max_{x\in\RR}h_{0,\ell}(x)=4\ell-8\eta_{\ell+1}^2.
\end{equation}
For $\ell\geq2$, the minimum is attained exactly at $x=\pm\xi_{\ell+1}$ and the maximum exactly at the zeros of smallest absolute value. For $\ell=1$, $h_{0,1}\equiv0$.
\end{theorem}

\begin{proof}
The confluent version of the Christoffel--Darboux identity \eqref{eq:CD} gives
\begin{equation}\label{eq:CD2}
\Omega_\ell(x)=2^{\ell+1}\ell! K_\ell(x,x).
\end{equation}
Put $K(x)=K_\ell(x,x)$. Since $\Omega_\ell$ is a constant multiple of $K$, we have $q_\ell=K'/K$ and
$\Omega_\ell''/\Omega_\ell=K''/K$, so that
$h_{0,\ell}=4\ell-(2xK'+K'')/K$. Moreover, $K'=2\sum_j p_jp_j'$ and
$p_j''=2xp_j'-2jp_j$ give
$2xK'+K''=4xK'+2\sum_j(p_j')^2-4\sum_j jp_j^2$. Using $p_j'=\sqrt{2j}\,p_{j-1}$ and
$xp_{j-1}=\sqrt{j/2}\,p_j+\sqrt{(j-1)/2}\,p_{j-2}$, we obtain
\begin{equation}\label{eq:Kder}
2xK'(x)+K''(x)=4\sum_{j=0}^{\ell}j p_j(x)^2
+4\sum_{j=1}^{\ell}j p_{j-1}(x)^2
+8\sum_{j=2}^{\ell}\sqrt{j(j-1)}p_j(x)p_{j-2}(x).
\end{equation}
The diagonal entries of $J_\ell^2$ are $j+1/2$ for $0\leq j<\ell$ and $\ell/2$ for $j=\ell$. The only other nonzero entries are $(J_\ell^2)_{j,j-2}=(J_\ell^2)_{j-2,j}=\sqrt{j(j-1)}/2$. Thus the right-hand side of \eqref{eq:Kder} equals $8\bm p^T(x) J_\ell^2\bm p(x)$, proving \eqref{eq:rayleigh}.  Since $J_\ell$ is real and symmetric, so is $J_\ell^2$. Moreover, the eigenvalues of $J_\ell^2$ are the squares of the zeros
of $H_{\ell+1}$. In particular,
\begin{equation*}
\lambda_{\min}(J_\ell^2)=\eta_{\ell+1}^2,\quad
\lambda_{\max}(J_\ell^2)=\xi_{\ell+1}^2.
\end{equation*}
Recall that the Rayleigh quotient of a real symmetric matrix $M$
is defined by
\begin{equation*}
\mathcal R_M(\bm v)=
\frac{\bm v^TM\bm v}{\bm v^T\bm v},
\quad \bm v\neq 0.
\end{equation*}
By the Rayleigh--Ritz principle, this quotient satisfies
\begin{equation*}
\lambda_{\min}(M)\leq \mathcal R_M(\bm v)
\leq \lambda_{\max}(M),
\end{equation*}
with equality if and only if $\bm v$ belongs to the corresponding
eigenspace (for $M=J_\ell^2$ and $a\neq0$, the eigenspace of $a^2$ is two-dimensional, spanned by $\bm p(a)$ and $\bm p(-a)$). Applying this principle to $M=J_\ell^2$ and
$\bm v=\bm p(x)$, we obtain
\begin{equation}\label{eq:Rayleighbounds}
\eta_{\ell+1}^2\leq
\frac{\bm p(x)^TJ_\ell^2\bm p(x)}
{\bm p(x)^T\bm p(x)}
\leq \xi_{\ell+1}^2.
\end{equation}
Consequently,
\begin{equation*}
4\ell-8\xi_{\ell+1}^2
\leq h_{0,\ell}(x)
\leq 4\ell-8\eta_{\ell+1}^2,
\quad x\in\RR.
\end{equation*}
It remains to show that both bounds are attained and to determine
the points at which equality holds. The three-term recurrence
relation for the orthonormal Hermite polynomials gives
\begin{equation}\label{eq:Jp}
J_\ell\bm p(x)=x\bm p(x)
-\sqrt{\frac{\ell+1}{2}}\,p_{\ell+1}(x)\bm e_\ell,
\end{equation}
where $\bm e_\ell$ is the last coordinate vector.
Thus, if $z$ is a zero of $H_{\ell+1}$, then
\begin{equation*}
J_\ell\bm p(z)=z\bm p(z),\quad
J_\ell^2\bm p(z)=z^2\bm p(z).
\end{equation*}
Since $\bm p(z)\neq 0$, it follows that
\begin{equation*}
h_{0,\ell}(z)=4\ell-8z^2.
\end{equation*}
Taking $|z|=\xi_{\ell+1}$ and $|z|=\eta_{\ell+1}$,
respectively, proves that both bounds in \eqref{eq:minmax}
are attained. Conversely, equality in either of the Rayleigh--Ritz bounds in \eqref{eq:Rayleighbounds} requires
\begin{equation}\label{eq:equalityRayleigh}
J_\ell^2\bm p(x)=a^2\bm p(x),
\end{equation}
where $a=\xi_{\ell+1}$ or $a=\eta_{\ell+1}$.
Applying $J_\ell$ to both sides of \eqref{eq:Jp}, we obtain
\begin{equation*}
J_\ell^2\bm p(x)=x^2\bm p(x)
-\sqrt{\frac{\ell+1}{2}}\,p_{\ell+1}(x)
(xI_{\ell+1}+J_\ell)\bm e_\ell.
\end{equation*}
For $\ell\geq 2$, the first coordinate of
$(xI_{\ell+1}+J_\ell)\bm e_\ell$ vanishes, since $J_\ell$
is tridiagonal. Therefore, comparing the first coordinates
in \eqref{eq:equalityRayleigh} and using $p_0(x)=1$, we obtain
$x^2=a^2$. This establishes the precise location of the global
extrema. Finally, for $\ell=1$, we have $J_1^2=I_2/2$, so that the
Rayleigh quotient is identically equal to $1/2$.
Hence $h_{0,1}(x)=0$ for all $x\in\RR$.
\end{proof}

\begin{corollary}\label{coro22}
Let $z_0,\ldots,z_\ell$ be the zeros of $H_{\ell+1}$. For $x\notin\{z_0,\ldots,z_\ell\}$,
\begin{equation*}
h_{0,\ell}(x)=4\ell-8\frac{\displaystyle\sum_{j=0}^{\ell}z_j^2(x-z_j)^{-2}}{\displaystyle\sum_{j=0}^{\ell}(x-z_j)^{-2}}.
\end{equation*}
The expression extends continuously to the zeros, and $h_{0,\ell}'(z_j)=0$ for every $j$.
\end{corollary}

\begin{proof}
Let $z_0,\ldots,z_\ell$ be the zeros of $H_{\ell+1}$.
By \eqref{eq:Jp}, the vectors
$\bm u_j=\bm p(z_j)/\sqrt{K_\ell(z_j,z_j)}$, $j=0,\ldots,\ell$, form an orthonormal basis of eigenvectors of $J_\ell$, with
corresponding eigenvalues $z_j$. Consequently, the spectral
decomposition of $J_\ell^2$ is given by
$
J_\ell^2=\sum_{j=0}^{\ell}z_j^2\bm u_j\bm u_j^T.
$
Substituting this decomposition into the Rayleigh quotient
in \eqref{eq:rayleigh}, we obtain
\begin{equation*}
\frac{\bm p^T(x)J_\ell^2\bm p(x)}
{\bm p^T(x)\bm p(x)}
=\sum_{j=0}^{\ell}z_j^2c_j(x),
\end{equation*}
where, using \eqref{eq:kernel} and recalling that $K(x)=K_\ell(x,x)$,
\begin{equation}\label{eq:weights}
c_j(x)=\frac{(\bm p^T(x)\bm u_j)^2}{K(x)}
=\frac{K_\ell^2(x,z_j)}{K(x)K_\ell(z_j,z_j)}.
\end{equation}
Since the vectors $\bm u_j$ form an orthonormal basis, we have
$c_j(x)\geq 0$ and $\sum_{j=0}^{\ell}c_j(x)=1$. Thus the Rayleigh quotient is a convex combination of the squares of the zeros of $H_{\ell+1}$. The weights in \eqref{eq:weights} can be further simplified using the Christoffel--Darboux formula \eqref{eq:CD0}.
Since $p_{\ell+1}(z_j)=0$, for $x\neq z_j$ we have
\begin{equation*}
K_\ell(x,z_j)=\sqrt{\frac{\ell+1}{2}}\,
\frac{p_{\ell+1}(x)p_\ell(z_j)}{x-z_j}.
\end{equation*}
On the other hand, the confluent Christoffel--Darboux formula \eqref{eq:CD},
together with the differentiation formula
$p_{\ell+1}'=\sqrt{2(\ell+1)}p_\ell$, yields
\begin{equation*}
K_\ell(z_j,z_j)
=\sqrt{\frac{\ell+1}{2}}\,
p_\ell(z_j)p_{\ell+1}'(z_j)
=(\ell+1)p_\ell^2(z_j).
\end{equation*}
Substituting these two identities into \eqref{eq:weights},
we obtain
\begin{equation*}
c_j(x)=\frac{p_{\ell+1}^2(x)}{2K(x)}
\frac{1}{(x-z_j)^2}.
\end{equation*}
In particular, the proportionality factor is independent of $j$.
Since the weights sum to one, it follows that
\begin{equation}\label{eq:weightszeros}
c_j(x)=\frac{(x-z_j)^{-2}}
{\displaystyle\sum_{i=0}^{\ell}(x-z_i)^{-2}},
\quad x\notin\{z_0,\ldots,z_\ell\}.
\end{equation}
These weights extend continuously to the zeros of $H_{\ell+1}$,
with $c_i(z_j)=\delta_{ij}$. Finally, to prove the derivative assertion, fix a zero $z_j$. Multiplying the numerator and denominator in
\eqref{eq:weightszeros} by $(x-z_j)^2$, we see that, as $x\to z_j$,
$c_j(x)=1+\mathcal O((x-z_j)^2),
c_i(x)=\mathcal O((x-z_j)^2),i\neq j.$
Hence
\begin{equation*}
h_{0,\ell}(x)
=4\ell-8\sum_{i=0}^{\ell}z_i^2c_i(x)
=4\ell-8z_j^2+\mathcal O((x-z_j)^2).
\end{equation*}
Since $h_{0,\ell}(z_j)=4\ell-8z_j^2$, we conclude that
$h_{0,\ell}'(z_j)=0$, as required.
\end{proof}

\begin{corollary}
Writing $m_\ell=\min_{x\in\RR}h_{0,\ell}(x)$, we have the
elementary bound
\begin{equation}\label{eq:elementary}
m_\ell\geq4-4\ell-8\sqrt{\ell(\ell-1)}
\geq-12\ell+8.
\end{equation}
Moreover, if $a_1=-2.338107\ldots$ is the largest zero
of the Airy function $\operatorname{Ai}(x)$, then
\begin{equation}\label{eq:airy}
m_\ell=-12\ell-16a_1\ell^{1/3}-24+\mathcal O(\ell^{-1/3}),
\quad \ell\to\infty.
\end{equation}
In particular, the elementary lower bound is asymptotically
sharp in the sense that
\begin{equation}\label{eq:asymlimit}
\lim_{\ell\to\infty}\frac{m_\ell}{\ell}=-12.
\end{equation}
\end{corollary}

\begin{proof}
Since $\xi_{\ell+1}$ is the largest eigenvalue of the Jacobi
matrix $J_\ell$, it can be bounded above by the maximum
absolute row sum of $J_\ell$. For $\ell\geq2$, we have
$
\xi_{\ell+1}\leq\|J_\ell\|_\infty
=\sqrt{\frac{\ell-1}{2}}+\sqrt{\frac{\ell}{2}}.
$
Squaring both sides gives
$
\xi_{\ell+1}^2\leq
\ell-\frac12+\sqrt{\ell(\ell-1)}.
$
Substituting this estimate into the exact expression
$m_\ell=4\ell-8\xi_{\ell+1}^2$ in \eqref{eq:minmax}, we obtain the first inequality in \eqref{eq:elementary}. The second one follows from $\sqrt{\ell(\ell-1)}\leq\ell-1/2$.
The case $\ell=1$ is immediate since $m_1=0$. To obtain a more precise estimate, we use the asymptotic behavior of the largest zero of the Hermite polynomials. The appearance of
the Airy function is related to the fact that the Hermite function
$\psi_n(x)=\e^{-x^2/2}H_n(x)$ satisfies the differential equation
$\psi_n''(x)=(x^2-2n-1)\psi_n(x)$, whose turning points are located at $x=\pm\sqrt{2n+1}$. The uniform asymptotic expansions near these turning points
are expressed in terms of Airy functions
(see \cite[Sections 2.8(iii), 12.10(vii)]{DLMF}).
In particular, the largest zero of $H_n$ satisfies
\begin{equation*}
\xi_n=\sqrt{2n+1}
+\frac{a_1}{2^{1/3}(2n+1)^{1/6}}
+\mathcal O(n^{-5/6}),
\end{equation*}
where $a_1$ is the largest zero of $\operatorname{Ai}$
(see \cite[Theorem~6.32]{Szego} and
\cite[Eqs.~(18.16.17)--(18.16.18)]{DLMF}).
Squaring this expansion and taking $n=\ell+1$ yields
\begin{equation*}
\xi_{\ell+1}^2
=2\ell+3+2a_1\ell^{1/3}+\mathcal O(\ell^{-1/3}).
\end{equation*}
Substituting this expression into $m_\ell=4\ell-8\xi_{\ell+1}^2$
gives \eqref{eq:airy}, from which \eqref{eq:asymlimit}
follows immediately.
\end{proof}

\section{The killed rational Ornstein--Uhlenbeck diffusion}\label{sec:killed}

\subsection{Construction and transition density}
Recall that the infinitesimal generator of a diffusion process with drift
$b$, diffusion coefficient $\sigma^2$, and killing rate $k$ is of the form
\begin{equation*}
\calA f=\frac{\sigma^2}{2}f''+bf'-kf,\quad k\geq0.
\end{equation*}
In our setting (see \eqref{eq:D}), the operator $-\calD_\ell+cI$
has diffusion coefficient $2$, drift $-2(x+q_\ell(x))$, and killing
rate $h_{0,\ell}(x)-c$. Thus, the condition $\calA 1\leq0$ is
equivalent to $c\leq m_\ell$, where
$m_\ell=\min_{x\in\RR}h_{0,\ell}(x)$.
By Theorem \ref{thm:extrema}, we have
$m_\ell=4\ell-8\xi_{\ell+1}^2$, where $\xi_{\ell+1}$ denotes the
largest zero of the Hermite polynomial $H_{\ell+1}$.
We choose the maximal admissible value $c=m_\ell$, corresponding
to the smallest constant shift required to ensure a nonnegative
killing rate.

Set $k_\ell(x)=h_{0,\ell}(x)-m_\ell$. Let $z_0<z_1<\cdots<z_\ell$ denote
the zeros of $H_{\ell+1}$, so that $\xi_{\ell+1}=z_\ell=-z_0$. By
Corollary~\ref{coro22} and \eqref{eq:weights}, we have
\begin{equation*}
k_\ell(x)=8\sum_{j=0}^{\ell}\big(\xi_{\ell+1}^2-z_j^2\big)\,c_j(x),
\end{equation*}
a convex combination of the nonnegative numbers
$8(\xi_{\ell+1}^2-z_j^2)$, which vanish only for $j=0$ and $j=\ell$. The infinitesimal generator that we will
study throughout this section is therefore given by (see \eqref{eq:omega})
\begin{equation}\label{eq:rates}
\calA_\ell=-\calD_\ell+m_\ell I
=\partial_x^2-2\left[x+q_\ell(x)\right]\partial_x-k_\ell(x).
\end{equation}
Let $\alpha_\ell$ denote the lowest eigenvalue of $-\calA_\ell$, which,
by \eqref{eq:D} with $n=0$, is given by
\begin{equation}\label{alfel}
\alpha_\ell=2(2\ell-2)-m_\ell=8\xi_{\ell+1}^2-4.
\end{equation}
For $\ell\geq2$, we have $m_\ell<0$. Indeed, the arithmetic mean
of the squared zeros of $H_{\ell+1}$ is
$\operatorname{tr}(J_\ell^2)/(\ell+1)=\ell/2$, and since these
squares are not all equal, it follows that
$\xi_{\ell+1}^2>\ell/2$.
Moreover, by \eqref{eq:minmax} and the fact that $h_{0,\ell}$
vanishes at infinity, the killing rate satisfies
\begin{equation*}
0\leq k_\ell(x)\leq8(\xi_{\ell+1}^2-\eta_{\ell+1}^2),\quad
\lim_{|x|\to\infty}k_\ell(x)=-m_\ell,
\end{equation*}
(note that $c_j(x)\to1/(\ell+1)$ as $|x|\to\infty$). For $\ell\geq2$, the killing rate vanishes precisely at
$x=\pm\xi_{\ell+1}$, whereas the case $\ell=1$ corresponds to
a conservative diffusion, with $k_1\equiv0$ and
$\alpha_1=0$.
\smallskip

Let $X$ be the conservative diffusion governed by the stochastic differential equation
\begin{equation}\label{eq:sde}
\mathrm dX_t=-2(X_t+q_\ell(X_t))\,\mathrm dt+\sqrt{2}\,\mathrm dB_t,
\end{equation}
where, as usual, $(B_t)_{t\geq0}$ denotes a standard one-dimensional Brownian motion. The drift is globally Lipschitz with at most linear growth, since $q_\ell$ and $q_\ell'$ are bounded rational functions with no real poles. Thus \eqref{eq:sde} has a unique nonexplosive strong solution. Its generator before killing is (see \eqref{eq:omega})
\begin{equation*}
\calL_\ell f=\frac{1}{w_\ell}(w_\ell f')',
\end{equation*}
since $w_\ell'/w_\ell=-2(x+q_\ell)$. The integrable weight $w_\ell$, after normalization, is its invariant probability density. Equivalently, \eqref{eq:sde} is a Langevin diffusion in the potential $x^2+2\log\Omega_\ell(x)$. The scale and speed densities are proportional to
$1/w_\ell$ and $w_\ell$, respectively. Since
$w_\ell(x)\int_0^x w_\ell^{-1}(y)\dd y\sim 1/(2x)$
as $x\to+\infty$, Feller's boundary classification
implies that $+\infty$ is a natural boundary
\cite{ItoMcKean,KarlinTaylor}. By symmetry, so is
$-\infty$.

To introduce killing, take a unit exponential random variable $E$ independent of $X$ and define
\begin{equation}\label{ttauu}
\tau=\inf\left\{t\geq0:\int_0^t k_\ell(X_s)\dd s\geq E\right\}.
\end{equation}
Conditionally on the trajectory of $X$ up to time $t$, the probability of survival is $\exp(-\int_0^t k_\ell(X_s)\dd s)$. The killed process, sent to a cemetery state at time $\tau$, therefore has sub-Markov semigroup
\begin{equation*}
T_t f(x)=\E_x[f(X_t)\one_{\{\tau>t\}}]
=\E_x\left[f(X_t)\exp\left(-\int_0^t k_\ell(X_s)\dd s\right)\right].
\end{equation*}
This is the \emph{Feynman--Kac semigroup} with generator $\calA_\ell=\calL_\ell-k_\ell$. We denote by $\varrho_\ell(t;x,y)$ the transition density of the
killed diffusion, defined by
$$
\varrho_\ell(t;x,y)\dd y=\Prob_x(X_t\in\dd y,\tau>t).
$$
Its integral
in $y$ is the survival probability $\Prob_x(\tau>t)$ rather than one
(see \cite{SE,KS} for the general setting). Using the exceptional Hermite polynomials $P_n$ defined in \eqref{eq:exceptional} and their corresponding squared norms $N_n$
given by \eqref{eq:norm}, we can now obtain a spectral representation of the transition density of the killed diffusion, as well as expressions
for its survival probability and mean lifetime. Throughout, we write $\langle f,h\rangle_w=\int_{\RR}fh\,w_\ell\dd x$
and $\|f\|_w^2=\langle f,f\rangle_w$ for the inner product and norm of
$L^2_{w_\ell}(\RR)$, so that $N_n=\|P_n\|_w^2$.

\begin{proposition}
The killed diffusion has transition density
\begin{equation}\label{eq:spectral}
\varrho_\ell(t;x,y)=w_\ell(y)\sum_{n\in\mathcal I_\ell}
\e^{-(\alpha_\ell+2n)t}\frac{P_n(x)P_n(y)}{N_n},\quad t>0.
\end{equation}
In particular, for $b_n=\int_{\RR}P_n(y)w_\ell(y)\dd y$,
\begin{equation}\label{eq:survival}
\begin{split}
\Prob_x(\tau>t)&=\sum_{n\in\mathcal I_\ell}\e^{-(\alpha_\ell+2n)t}\frac{b_n P_n(x)}{N_n},\quad t>0,\\
\E_x\tau&=\int_0^\infty\Prob_x(\tau>t)\dd t.
\end{split}
\end{equation}
\end{proposition}
\begin{proof}
Let $U:L^2_{w_\ell}(\RR)\to L^2(\RR)$ be the unitary map $Uf=w_\ell^{1/2}f$. Writing $V=-\log w_\ell=x^2+2\log\Omega_\ell$, we have
\begin{equation*}
U(-\calA_\ell)U^{-1}=-\partial_x^2+\frac{(V')^2}{4}-\frac{V''}{2}+k_\ell.
\end{equation*}
Substituting \eqref{eq:D} and \eqref{eq:rates}, we obtain the Schr\"odinger operator
\begin{equation}\label{eq:schrod}
-\partial_x^2+x^2+8\xi_{\ell+1}^2-1-2q_\ell'(x).
\end{equation}
Since $q_\ell'$ is bounded, the Kato--Rellich theorem (bounded perturbations of the harmonic oscillator) implies essential self-adjointness on $C_c^\infty(\RR)$ and compact resolvent. Its closure agrees with the symmetric Feynman--Kac realization of $-\calA_\ell$ under $U$. The functions $UP_n$ are smooth and rapidly decreasing, hence belong to its domain. By \eqref{eq:D}--\eqref{eq:norm}, $P_n/\sqrt{N_n}$ form an orthonormal eigenbasis of $-\calA_\ell$, with eigenvalues $2(n+2\ell-2)-m_\ell=\alpha_\ell+2n$. The spectral theorem thus gives, initially in $L^2_{w_\ell}(\RR)$,
\begin{equation*}
T_tf=\sum_{n\in\mathcal I_\ell}\e^{-(\alpha_\ell+2n)t}
\frac{\langle f,P_n\rangle_w}{\|P_n\|_w^2}\,P_n.
\end{equation*}
The heat kernel relative to $w_\ell(y)\dd y$ is continuous and symmetric with finite diagonal for $t>0$, as follows from \eqref{eq:schrod} by comparison with the harmonic oscillator heat kernel. The semigroup identity and Parseval's identity imply that its rows at time $t/2$ belong to $L^2_{w_\ell}$; expanding the inner product of two such rows gives \eqref{eq:spectral}, with absolute convergence by Cauchy--Schwarz. Taking $f=1$ (which belongs to $L^2_{w_\ell}$) gives \eqref{eq:survival}, the second identity there being the tail-integral formula for the expectation of a nonnegative random variable.
\end{proof}

\subsection{Relation to the classical Ornstein--Uhlenbeck process}
The underlying diffusion \eqref{eq:sde} differs from the classical Ornstein--Uhlenbeck (OU) process only by the rational drift correction $-2q_\ell$. Since $q_\ell(x)=2\ell/x+\mathcal O(x^{-3})$, the linear confining drift dominates at infinity. A more precise relation holds at the level of semigroups. Let $\calL_{\rm OU}=\partial_x^2-2x\partial_x$ and $s=1/\Omega_\ell$. Using $s'/s=-q_\ell$ and $s''/s=q_\ell^2-q_\ell'$, direct differentiation gives
\begin{equation*}
\calA_\ell=s^{-1}\big(\calL_{\rm OU}+2q_\ell'-8\xi_{\ell+1}^2\big)s.
\end{equation*}
The Feynman--Kac formula (the potential $2q_\ell'$ is bounded) consequently yields
\begin{equation*}
T_t f(x)=\Omega_\ell(x)\e^{-8\xi_{\ell+1}^2t}\E_x^{\rm OU}\left[
\frac{f(Y_t)}{\Omega_\ell(Y_t)}\exp\left(2\int_0^t q_\ell'(Y_s)\dd s\right)\right],
\end{equation*}
where $Y$ is the classical OU diffusion, satisfying $\mathrm dY_t=-2Y_t\mathrm dt+\sqrt2\,\mathrm dB_t$. This equality also follows from the unitary map $f\mapsto sf$ from $L^2_{w_\ell}(\mathbb{R})$ onto $L^2_{\e^{-x^2}}(\mathbb{R})$. Conditioning on $Y_t=y$ gives a representation of $\varrho_\ell$ in terms of a classical OU bridge; its exponential functional is precisely the one evaluated in \cite[Proposition~1]{KY26}, after replacing their time parameter by $2t$.

The infinite series \eqref{eq:spectral} can in fact be summed
using the \emph{generalized Mehler formula} for exceptional Hermite polynomials \cite{Pupasov,KYMehler,KY26}. Recall that the classical Mehler formula provides the bilinear generating function for Hermite polynomials,
\begin{equation*}
\sum_{n=0}^\infty z^n\frac{H_n(x)H_n(y)}{2^n n!}
=\frac{1}{\sqrt{1-z^2}}
\exp\left(\frac{2zxy-z^2(x^2+y^2)}{1-z^2}\right),
\quad |z|<1.
\end{equation*}
The remarkable feature of its exceptional counterpart is that
the corresponding bilinear generating function differs from
the classical one only by a polynomial factor in $z$.
More precisely, in the normalization \eqref{eq:norm}, we have
\begin{equation}\label{eq:genmehler}
\sqrt\pi\sum_{n\in\mathcal I_\ell}
z^n\frac{P_n(x)P_n(y)}{N_n}
=\frac{1}{\sqrt{1-z^2}}
\exp\left(\frac{2zxy-z^2(x^2+y^2)}{1-z^2}\right)
\sum_{j=0}^{\ell+2}z^jQ_j(x,y),
\end{equation}
where $Q_j(x,y)$, $0\leq j\leq\ell+2$, are the so-called
\emph{connection polynomials}. These are symmetric bivariate polynomials, independent of $z$, which account for the modification of the classical Mehler kernel induced by the Darboux transformation associated with $F=\{\ell,\ell+1\}$. For completeness, we give their explicit expressions by specializing the results in \cite[Equation (6) and Theorem 3]{KY26}
to our setting. Let
\begin{equation*}
C_j(x,y)=
\begin{cases}
\displaystyle\frac{H_j(x)H_j(y)}{2^j j!},&j\geq0,\\
0,&j<0.
\end{cases}
\end{equation*}
The connection polynomials are then given by
\begin{equation}\label{Q0xy}
Q_0(x,y)=4\ell(\ell+1)
\Omega_{\ell-1}(x)\Omega_{\ell-1}(y),
\end{equation}
and, for $1\leq j\leq\ell+2$,
\begin{equation}\label{Qjxy}
\begin{split}
Q_j(x,y)={}&2^{\ell+2}(\ell+1)!H_\ell(x)H_\ell(y)
\big[C_{\ell+2-j}(x,y)-C_{\ell-j}(x,y)\big]\\
&-2^{\ell+1}\ell!H_{\ell+1}(x)H_{\ell+1}(y)
\big[C_{\ell+1-j}(x,y)-C_{\ell-1-j}(x,y)\big],
\end{split}
\end{equation}
Thus, all the connection polynomials
can be computed explicitly in terms of classical Hermite
polynomials. Setting $z=\e^{-2t}$ in \eqref{eq:genmehler} and multiplying
both sides by $\e^{-\alpha_\ell t}w_\ell(y)/\sqrt\pi$, we obtain
the following closed-form expression for the transition density
of the killed diffusion:
\begin{equation}\label{eq:mehler}
\varrho_\ell(t;x,y)=
\frac{\e^{-\alpha_\ell t}\varrho_{\rm OU}(t;x,y)}
{\Omega_\ell^2(y)}
\sum_{j=0}^{\ell+2}\e^{-2jt}Q_j(x,y),
\end{equation}
where
\begin{equation*}
\varrho_{\rm OU}(t;x,y)=\frac{1}{\sqrt{\pi(1-\e^{-4t})}}
\exp\left(-\frac{(y-x\e^{-2t})^2}{1-\e^{-4t}}\right)
\end{equation*}
is the transition density of the classical Ornstein--Uhlenbeck
process with infinitesimal generator
$\partial_x^2-2x\partial_x$. Formula \eqref{eq:mehler} provides a direct connection between
our killed diffusion and the classical Ornstein--Uhlenbeck
process. Apart from the exponential factor $\e^{-\alpha_\ell t}$,
the transition density is obtained from the classical OU density
by multiplication by a rational function of the spatial
variables whose time dependence is polynomial in $\e^{-2t}$.
In particular, the infinite spectral expansion
\eqref{eq:spectral} is replaced by a finite sum involving
only classical Hermite polynomials.

\begin{example}\label{Ex32}
For $\ell=2$, $\Omega_2(x)=8(4x^4+3)$, $\xi_3=\sqrt{3/2}$, $m_2=-4$ and $\alpha_2=8$. Thus
\begin{equation*}
\calA_2=\partial_x^2-\left(2x+\frac{32x^3}{4x^4+3}\right)\partial_x
-\frac{4(2x^2-3)^2}{4x^4+3}.
\end{equation*}
The drift is directed towards the origin, but the killing rate is maximal there ($k_2(0)=12$) and vanishes at $\pm\sqrt{3/2}$. Figure~\ref{fig:killing} illustrates these competing mechanisms. 
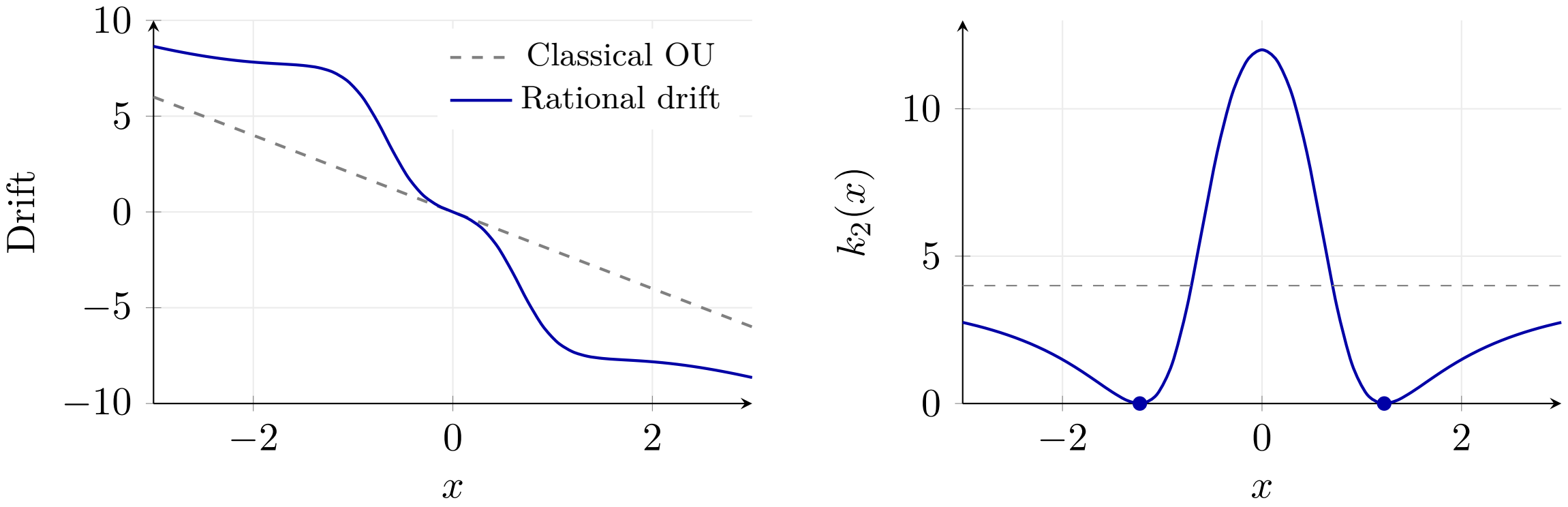
\begin{figure}[htbp]
\centering
\begin{tikzpicture}
\begin{axis}[width=.48\textwidth,height=5.3cm,xmin=-3,xmax=3,ymin=-10,ymax=10,
 xlabel={$x$},ylabel={Drift},axis lines=left,grid=major,grid style={gray!15},
 legend style={font=\footnotesize,at={(0.98,0.98)},anchor=north east,draw=none,fill=white},
 samples=41,every axis plot/.append style={smooth},domain=-3:3]
\addplot[gray,dashed,thick,samples=2]{-2*x};\addlegendentry{Classical OU}
\addplot[blue!65!black,thick]{-2*x-32*x^3/(4*x^4+3)};\addlegendentry{Rational drift}
\end{axis}
\begin{axis}[at={(.51\textwidth,0)},anchor=south west,width=.48\textwidth,height=5.3cm,
xmin=-3,xmax=3,ymin=0,ymax=13,xlabel={$x$},ylabel={$k_2(x)$},axis lines=left,
 grid=major,grid style={gray!15},samples=41,every axis plot/.append style={smooth},domain=-3:3]
\addplot[blue!65!black,thick]{4*(2*x^2-3)^2/(4*x^4+3)};
\addplot[gray,dashed,samples=2]{4};
\addplot[only marks,mark=*,mark size=1.8pt,blue!65!black] coordinates {(-1.224744871,0) (1.224744871,0)};
\end{axis}
\end{tikzpicture}
\caption{Drift and optimal killing for $F=\{2,3\}$. The dashed line on the right is the limiting killing rate $-m_2=4$.}\label{fig:killing}
\end{figure}

The connection polynomials \eqref{Q0xy}--\eqref{Qjxy} can be computed explicitly
\begin{equation*}
\begin{split}
Q_0(x,y)&=384(2x^2+1)(2y^2+1),\\
Q_1(x,y)&=-Q_3(x,y)=-512xy(4x^2y^2-3),\\
Q_2(x,y)&=64(16x^4y^4+12x^4+12y^4-48x^2y^2-3),\\
Q_4(x,y)&=384(2x^2-1)(2y^2-1).
\end{split}
\end{equation*}
Hence, by \eqref{eq:mehler}, with $z=\e^{-2t}$,
\begin{equation}\label{eq:rho2}
\varrho_2(t;x,y)=\frac{\e^{-8t}\varrho_{\rm OU}(t;x,y)}{(4y^4+3)^2}
\,R_z(x,y),
\end{equation}
where
\begin{equation*}
\begin{split}
R_z(x,y)={}&6(2x^2+1)(2y^2+1)-8z(1-z^2)\,xy(4x^2y^2-3)\\
&+z^2(16x^4y^4+12x^4+12y^4-48x^2y^2-3)+6z^4(2x^2-1)(2y^2-1).
\end{split}
\end{equation*}
Since $R_1(x,y)=(4x^4+3)(4y^4+3)$, we recover
$\varrho_2(t;x,y)\sim\varrho_{\rm OU}(t;x,y)\,\Omega_2(x)/\Omega_2(y)$
as $t\to0$, whereas the term of order $z^0$ gives
\begin{equation*}
\lim_{t\to\infty}\e^{8t}\varrho_2(t;x,y)
=\frac{6}{\sqrt\pi}\,\frac{(2x^2+1)(2y^2+1)\e^{-y^2}}{(4y^4+3)^2},
\end{equation*}
in agreement with the ground-state asymptotics of
Section~\ref{sec:Q}. Figure~\ref{fig:transition} compares \eqref{eq:rho2} with the
classical OU density. Starting at the origin, where the killing rate is maximal, the mass is lost very quickly (only about $14\%$ of the paths survive up to $t=0.2$). Starting at $x=2$, the rational drift pushes the process towards the origin faster than
the OU drift. Conditioned on survival, the law of $X_t$ approaches the principal quasi-stationary distribution $\nu_2^*$ (see Proposition \ref{prop:attraction} below), which has a local minimum at the origin, and the survival probabilities decay at the rate $\alpha_2=8$.

\begin{figure}[htbp]
\centering
\begin{tikzpicture}[
  declare function={
    zz(\t)=exp(-2*\t);
    rOU(\t,\x,\y)=exp(-(\y-\x*zz(\t))^2/(1-zz(\t)^2))/sqrt(pi*(1-zz(\t)^2));
    BB(\t,\x,\y)=6*(2*\x^2+1)*(2*\y^2+1)
      -8*zz(\t)*(1-zz(\t)^2)*\x*\y*(4*\x^2*\y^2-3)
      +zz(\t)^2*(16*\x^4*\y^4+12*\x^4+12*\y^4-48*\x^2*\y^2-3)
      +6*zz(\t)^4*(2*\x^2-1)*(2*\y^2-1);
    rK(\t,\x,\y)=exp(-8*\t)*rOU(\t,\x,\y)*BB(\t,\x,\y)/(4*\y^4+3)^2;
  }]
\begin{groupplot}[
  group style={group size=2 by 2, horizontal sep=1.3cm, vertical sep=1.9cm},
  width=0.5\textwidth, height=5cm, axis lines=left,
  grid=major, grid style={gray!15}, samples=51, every axis plot/.append style={smooth},
  tick label style={font=\scriptsize}, label style={font=\footnotesize},
  title style={font=\footnotesize},
  legend style={font=\tiny, draw=none, fill=white, fill opacity=0.85, text opacity=1},
  legend cell align=left]
\nextgroupplot[title={(a) $x=0$}, xlabel={$y$}, xmin=-2.5, xmax=2.5, ymin=0,
  domain=-2.5:2.5, legend pos=north east]
\addplot[blue!65!black, thick] {rK(0.05,0,x)}; \addlegendentry{$t=0.05$}
\addplot[red!70!black, thick] {rK(0.1,0,x)};    \addlegendentry{$t=0.1$}
\addplot[green!45!black, thick] {rK(0.2,0,x)};  \addlegendentry{$t=0.2$}
\addplot[blue!65!black, dashed] {rOU(0.05,0,x)};
\addplot[red!70!black, dashed] {rOU(0.1,0,x)};
\addplot[green!45!black, dashed] {rOU(0.2,0,x)};
\nextgroupplot[title={(b) $x=2$}, xlabel={$y$}, xmin=-1.5, xmax=3, ymin=0,
  domain=-1.5:3, legend pos=north west]
\addplot[blue!65!black, thick] {rK(0.05,2,x)}; \addlegendentry{$t=0.05$}
\addplot[red!70!black, thick] {rK(0.2,2,x)};    \addlegendentry{$t=0.2$}
\addplot[green!45!black, thick] {rK(0.5,2,x)};  \addlegendentry{$t=0.5$}
\addplot[blue!65!black, dashed] {rOU(0.05,2,x)};
\addplot[red!70!black, dashed] {rOU(0.2,2,x)};
\addplot[green!45!black, dashed] {rOU(0.5,2,x)};
\nextgroupplot[title={(c) conditioned on survival, $x=2$}, xlabel={$y$},
  xmin=-2.5, xmax=2.5, ymin=0, ymax=1.6, domain=-2.5:2.5,
  legend columns=2, legend pos=north west]
\addplot[blue!65!black, thick] {rK(0.1,2,x)/0.9077223991};  \addlegendentry{$t=0.1$}
\addplot[red!70!black, thick] {rK(0.3,2,x)/0.4091329858};   \addlegendentry{$t=0.3$}
\addplot[green!45!black, thick] {rK(0.6,2,x)/0.04625190677};\addlegendentry{$t=0.6$}
\addplot[black, dashed, thick] {(2*x^2+1)*exp(-x^2)/(4*x^4+3)^2/0.1890300663};
  \addlegendentry{$\nu_2^*$}
\addplot[gray, densely dotted, thick] {exp(-x^2)/sqrt(pi)};
  \addlegendentry{OU stationary}
\nextgroupplot[title={(d) $\Prob_x(\tau>t)$}, xlabel={$t$}, ymode=log,
  xmin=0, xmax=1.5, ymin=1e-6, ymax=2, legend pos=south west]
\addplot[blue!65!black, thick] coordinates {(0,1) (0.1,0.3453) (0.2,0.1396) (0.3,0.06001) (0.4,0.02646) (0.5,0.0118) (0.6,0.005281) (0.7,0.002369) (0.8,0.001064) (0.9,0.0004779) (1,0.0002147) (1.1,9.646e-05) (1.2,4.334e-05) (1.3,1.947e-05) (1.4,8.75e-06) (1.5,3.932e-06)};
  \addlegendentry{$x=0$}
\addplot[red!70!black, thick] coordinates {(0,1) (0.1,0.7951) (0.2,0.4444) (0.3,0.2177) (0.4,0.1014) (0.5,0.0463) (0.6,0.02095) (0.7,0.009441) (0.8,0.004248) (0.9,0.00191) (1,0.0008584) (1.1,0.0003858) (1.2,0.0001733) (1.3,7.789e-05) (1.4,3.5e-05) (1.5,1.573e-05)};
  \addlegendentry{$x=\xi_3$}
\addplot[green!45!black, thick] coordinates {(0,1) (0.1,0.8511) (0.2,0.7319) (0.3,0.502) (0.4,0.2827) (0.5,0.1423) (0.6,0.06762) (0.7,0.03121) (0.8,0.0142) (0.9,0.006418) (1,0.002891) (1.1,0.001301) (1.2,0.0005848) (1.3,0.0002628) (1.4,0.0001181) (1.5,5.307e-05)};
  \addlegendentry{$x=2.5$}
\addplot[black, dashed, domain=0:1.5, samples=2] {exp(-8*x)};
  \addlegendentry{$\e^{-8t}$}
\end{groupplot}
\end{tikzpicture}
\caption{Killed diffusion for $F=\{2,3\}$. (a)--(b) Transition density
$\varrho_2(t;x,\cdot)$ (solid) compared with the classical OU density
$\varrho_{\rm OU}(t;x,\cdot)$ (dashed). (c) Conditioned density
$\varrho_2(t;x,\cdot)/\Prob_x(\tau>t)$, converging to the principal
quasi-stationary distribution $\nu_2^*$ (see Proposition \ref{prop:attraction} below).
(d) Survival probabilities, which decay at the rate $\alpha_2=8$.}\label{fig:transition}
\end{figure}
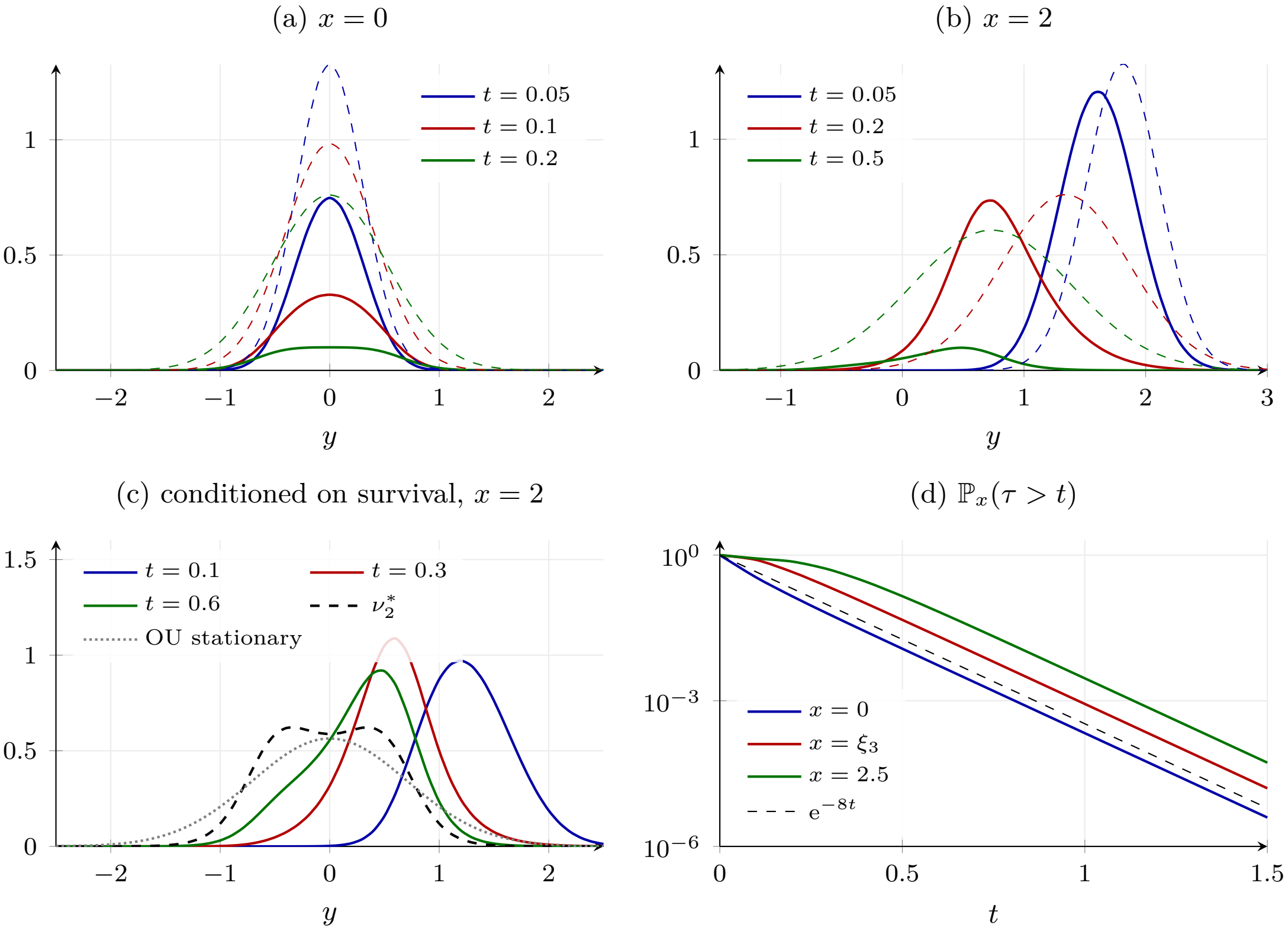

\end{example}

\section{Ground-state transformation, principal quasi-stationary distribution and the \texorpdfstring{$Q$}{Q}-process}\label{sec:Q}

The ground state (the eigenfunction associated with the lowest eigenvalue) is positive and can be written explicitly. Expanding the Wronskian defining $P_0$ along the row corresponding to $H_0=1$ and using \eqref{eq:hermite}, we obtain
\begin{equation*}
P_0=\Wr[H_\ell',H_{\ell+1}']=4\ell(\ell+1)\Omega_{\ell-1}.
\end{equation*}
In particular, with the convention $\Omega_0=2$ and $\alpha_\ell$ in \eqref{alfel},
\begin{equation}\label{eq:ground}
g_\ell=\Omega_{\ell-1}>0,\quad
\calA_\ell g_\ell=-\alpha_\ell g_\ell.
\end{equation}
The ground-state (or Doob $h$-) transform removes the killing term by conjugating with $g_\ell$ and shifting the eigenvalue to zero. By the product rule and \eqref{eq:ground},
\begin{equation}\label{eq:doob}
\calL_\ell^Q f=g_\ell^{-1}\calA_\ell(g_\ell f)+\alpha_\ell f
=f''-2(x+q_\ell-q_{\ell-1})f',
\end{equation}
where $q_0=0$. Its semigroup is
\begin{equation*}
T_t^Qf(x)=\frac{\e^{\alpha_\ell t}}{g_\ell(x)}T_t(g_\ell f)(x).
\end{equation*}
Since $T_tg_\ell=\e^{-\alpha_\ell t}g_\ell$ by the spectral expansion (pointwise by continuity), this positive semigroup satisfies $T_t^Q1=1$. Hence it defines a conservative diffusion. The generator \eqref{eq:doob} is twice that of the rational OU extension associated with the Krein--Adler pair $(\ell,\ell+1)$ in \cite[Theorem~1]{KY26}. We will see below why it is the $Q$-process, i.e., the process conditioned to survive indefinitely (see \cite{Pinsky,CV,SE,KS}).

Setting $\rho=g_\ell^2w_\ell$, we have $\calL_\ell^Q f=\rho^{-1}(\rho f')'$. Thus the unique invariant probability density is
\begin{equation*}
\pi_\ell^Q(x)=\frac{g_\ell^2(x)w_\ell(x)}{\|g_\ell\|_w^2}
=\frac{4\ell(\ell+1)}{\sqrt\pi}\frac{\Omega_{\ell-1}^2(x)}{\Omega_\ell^2(x)}\e^{-x^2},
\end{equation*}
where $\|g_\ell\|_w^2=\langle g_\ell,g_\ell\rangle_w=N_0/[4\ell(\ell+1)]^2$ by \eqref{eq:norm}. Uniqueness follows from irreducibility of the regular diffusion on $\RR$. The map $f\mapsto g_\ell f$ is unitary from $L^2_\rho(\mathbb{R})$ to $L^2_{w_\ell}(\RR)$ and intertwines $-\calL_\ell^Q$ with $-\calA_\ell-\alpha_\ell I$. Consequently, its orthogonal eigenfunctions are $P_n/g_\ell$ and the spectrum of $-\calL_\ell^Q$ is $\{2n:n\in\mathcal I_\ell\}$. The semigroup transformation also gives the relation between the killed and conservative transition densities
\begin{equation*}
\varrho_\ell(t;x,y)=\e^{-\alpha_\ell t}\frac{g_\ell(x)}{g_\ell(y)}\varrho_\ell^Q(t;x,y).
\end{equation*}

A probability measure $\nu$ on $\RR$ is called \emph{quasi-stationary}
if the conditional distribution of the process given survival
remains unchanged over time, i.e.,
\begin{equation*}
\Prob_\nu(X_t\in B\mid\tau>t)=\nu(B),
\end{equation*}
for every Borel set $B\subseteq\RR$ and $t>0$, where $\tau$ denotes
the killing time of the diffusion (see \eqref{ttauu}) and
$\Prob_\nu$ denotes the probability law of the process with initial distribution $\nu$. By the semigroup property, its survival probability must be
exponential, $\Prob_\nu(\tau>t)=\e^{-\beta t}$ for some $\beta\geq0$.
Equivalently, $\nu$ is a quasi-stationary distribution if
\begin{equation*}
\nu T_t=\e^{-\beta t}\nu,\quad t\geq0,
\end{equation*}
where $(T_t)_{t\geq0}$ is the sub-Markov semigroup of the killed
diffusion and $\beta$ is called the \emph{absorption rate}.
Here and below, we use the notation
\begin{equation*}
\nu(f)=\int_{\RR}f(x)\nu(\dd x),\quad
(\nu T_t)(f)=\nu(T_tf),
\end{equation*}
for every bounded measurable function $f$. With a slight abuse of notation, we use the same symbol for an absolutely continuous measure and its density.

The ground-state transformation provides a natural framework for
studying the long-time behavior of the killed diffusion. 
The following proposition identifies the quasi-stationary
distribution associated with the ground state, establishes the
asymptotic behavior of the survival probability, and gives
sufficient conditions for convergence to this distribution.
Moreover, it justifies the probabilistic interpretation of the
Doob-transformed diffusion as the original process conditioned
to survive indefinitely.

\begin{proposition}\label{prop:attraction}
Assume $\ell\geq2$. The probability measure with density
\begin{equation}\label{eq:principalQSD}
\nu_\ell^*(x)=
\frac{g_\ell(x)w_\ell(x)}{\langle g_\ell,1\rangle_w}
\end{equation}
is a quasi-stationary distribution with absorption rate
$\alpha_\ell$. We refer to it as the \emph{principal
quasi-stationary distribution}. For each initial point $x\in\RR$, the survival probability satisfies
\begin{equation}\label{eq:survasym}
\lim_{t\to\infty}\e^{\alpha_\ell t}\Prob_x(\tau>t)
=\frac{g_\ell(x)\langle g_\ell,1\rangle_w}{\|g_\ell\|_w^2}.
\end{equation}
In particular, the killing time $\tau$ is almost surely finite and has finite expectation. Under $\nu_\ell^*$, $\tau$ is exponentially distributed with rate $\alpha_\ell$. Moreover, the conditional distribution of $X_t$ given survival
converges in total variation to the principal quasi-stationary
distribution, with
\begin{equation*}
\sup_{B\in\mathcal B(\RR)}
\left|\Prob_x(X_t\in B\mid\tau>t)
-\int_B\nu_\ell^*(y)\dd y\right|
=\mathcal{O}_x(\e^{-2t}),
\end{equation*}
as $t\to\infty$, where $\mathcal B(\RR)$ denotes the Borel
$\sigma$-algebra on $\RR$. Convergence in total variation also
holds for any initial probability measure $\mu$ satisfying
\begin{equation}\label{eq:attractioncondition}
\int_{\RR}g_\ell(x)\mu(\dd x)<\infty,
\end{equation}
that is, since $g_\ell$ is a strictly positive polynomial of degree
$2\ell-2$, for any $\mu$ with finite absolute moment of order $2\ell-2$. Finally, the conservative diffusion with infinitesimal generator
\eqref{eq:doob} is the limit, in total variation on each fixed
finite time interval, of the killed diffusion conditioned to
survive up to time $t$, as $t\to\infty$.
\end{proposition}

\begin{proof}
By the symmetry of $T_t$ in $L^2_{w_\ell}(\RR)$ and the
eigenfunction identity
$T_tg_\ell=\e^{-\alpha_\ell t}g_\ell$, we have
\begin{equation*}
\nu_\ell^*(T_tf)
=\frac{\langle T_tf,g_\ell\rangle_w}
{\langle g_\ell,1\rangle_w}=\frac{\langle f,T_tg_\ell\rangle_w}
{\langle g_\ell,1\rangle_w}
=\e^{-\alpha_\ell t}\nu_\ell^*(f),
\end{equation*}
for every bounded measurable function $f$, where we use
$\nu_\ell^*(f)$ to denote integration against the density
\eqref{eq:principalQSD}. This proves quasi-stationarity with absorption rate $\alpha_\ell$. Since $0,1\in\mathcal I_\ell$ for $\ell\geq2$, the two lowest
eigenvalues of $-\calA_\ell$ are $\alpha_\ell$ and
$\alpha_\ell+2$. Thus, the spectral gap above the ground
state is equal to $2$. Separating the contribution of the
ground state from the remaining terms in the spectral
representation \eqref{eq:spectral}, we obtain
\begin{equation}\label{eq:L2convergence}
\left\|\e^{\alpha_\ell t}T_tf-
\frac{g_\ell\langle f,g_\ell\rangle_w}{\|g_\ell\|_w^2}
\right\|_w
\leq\e^{-2t}\|f\|_w.
\end{equation}
Indeed, after removing the orthogonal projection onto the
ground state, all the remaining spectral terms decay at
least as fast as $\e^{-2t}$. To pass from this $L^2$ estimate to pointwise convergence, define
\begin{equation*}
R_tf=\e^{\alpha_\ell t}T_tf-
\frac{g_\ell\langle f,g_\ell\rangle_w}{\|g_\ell\|_w^2}.
\end{equation*}
By the semigroup property and the eigenfunction identity for
$g_\ell$, we have $R_tf=\e^{\alpha_\ell}T_1R_{t-1}f$ for
$t\geq1$. Therefore, by the Cauchy--Schwarz inequality and
\eqref{eq:L2convergence},
\begin{equation*}
|R_tf(x)|
\leq\e^{\alpha_\ell}
\left(\int_{\RR}
\frac{\varrho_\ell(1;x,y)^2}{w_\ell(y)}\dd y\right)^{1/2}
\|R_{t-1}f\|_w\leq C_\ell(x)\e^{-2t}\|f\|_w,
\end{equation*}
where $C_\ell(x)$ is a finite constant independent of $t$
and $f$. The finiteness of this constant follows from the
symmetry of the transition kernel with respect to the measure
$w_\ell(x)\dd x$ and the Chapman--Kolmogorov equation, which
give
\begin{equation*}
\int_{\RR}\frac{\varrho_\ell^2(1;x,y)}{w_\ell(y)}\dd y
=\frac{\varrho_\ell(2;x,x)}{w_\ell(x)}<\infty.
\end{equation*}
Consequently, since $w_\ell$ is integrable, we obtain
\begin{equation}\label{eq:pointwiseconvergence}
\e^{\alpha_\ell t}T_tf(x)=
\frac{g_\ell(x)\langle f,g_\ell\rangle_w}{\|g_\ell\|_w^2}
+\mathcal{O}_x(\e^{-2t}),
\end{equation}
uniformly over all measurable functions $f$ with $|f|\leq1$. Taking $f=1$ and recalling that
$T_t1(x)=\Prob_x(\tau>t)$ proves \eqref{eq:survasym}.
Since $\alpha_\ell>0$, it follows that
\begin{equation*}
\Prob_x(\tau=\infty)=0,\quad
\E_x\tau=\int_0^\infty\Prob_x(\tau>t)\dd t<\infty.
\end{equation*}
Furthermore, using \eqref{eq:pointwiseconvergence}, we obtain
\begin{equation*}
\E_x[f(X_t)\mid\tau>t]
=\frac{T_tf(x)}{T_t1(x)}=\frac{\langle f,g_\ell\rangle_w}
{\langle g_\ell,1\rangle_w}+\mathcal{O}_x(\e^{-2t}),
\end{equation*}
uniformly for $|f|\leq1$. Taking $f=\one_B$ and the supremum
over all Borel sets $B$ yields the asserted convergence in
total variation. To extend this result to more general initial distributions,
observe that $g_\ell$ is a strictly positive polynomial with
a positive minimum on $\RR$. By positivity of the semigroup
and the eigenfunction identity for $g_\ell$,
\begin{equation}\label{eq:domination}
\e^{\alpha_\ell t}|T_tf(x)|
\leq
\frac{\|f\|_\infty}{\inf_{\RR}g_\ell}
\e^{\alpha_\ell t}T_tg_\ell(x)
=\frac{\|f\|_\infty g_\ell(x)}{\inf_{\RR}g_\ell}.
\end{equation}
Under condition \eqref{eq:attractioncondition}, this upper
bound is integrable with respect to $\mu$. Thus, dominated convergence applied to $x\mapsto\sup_{|f|\leq1}|R_tf(x)|$, which tends to zero pointwise by \eqref{eq:pointwiseconvergence} and is bounded by a constant multiple of $g_\ell$ by \eqref{eq:domination}, gives
\begin{equation*}
\lim_{t\to\infty}\E_\mu[f(X_t)\mid\tau>t]
=\lim_{t\to\infty}\frac{\mu(T_tf)}{\mu(T_t1)}
=\frac{\langle f,g_\ell\rangle_w}
{\langle g_\ell,1\rangle_w}.
\end{equation*}
This proves convergence in total variation for the stated class of initial distributions. Finally, fix $s>0$ and let $A$ be an event depending only on
the trajectory of the killed diffusion up to time $s$.
For $t>s$, the Markov property gives
\begin{equation*}
\Prob_x(A\mid\tau>t)=
\frac{\E_x[\one_A\one_{\{\tau>s\}}T_{t-s}1(X_s)]}
{T_t1(x)}.
\end{equation*}
Here $T_{t-s}1(X_s)$ represents the probability of surviving
for the remaining time $t-s$, starting from the position
$X_s$ at time $s$. Using the asymptotic formula
\eqref{eq:survasym} and the domination property
\eqref{eq:domination}, together with
$T_sg_\ell(x)=\e^{-\alpha_\ell s}g_\ell(x)$, we obtain
\begin{equation*}
\lim_{t\to\infty}\Prob_x(A\mid\tau>t)
=\frac{\e^{\alpha_\ell s}}{g_\ell(x)}
\E_x[\one_A\one_{\{\tau>s\}}g_\ell(X_s)].
\end{equation*}
The expression on the right-hand side is precisely the
probability of the event $A$ under the law of the
Doob-transformed diffusion, whose transition semigroup is
given by
\begin{equation*}
T_s^Qf(x)=
\frac{\e^{\alpha_\ell s}}{g_\ell(x)}T_s(g_\ell f)(x).
\end{equation*}
Moreover, the density of the conditioned law with respect to the law of the killed diffusion on $\{\tau>s\}$ is $T_{t-s}1(X_s)/T_t1(x)$, which converges to $\e^{\alpha_\ell s}g_\ell(X_s)/g_\ell(x)$; dominated convergence (or Scheffé's lemma) shows that the convergence is uniform
over all events $A$ observable up to time $s$, and hence
holds in total variation. This justifies the interpretation
of the conservative diffusion \eqref{eq:doob} as the
original killed diffusion conditioned to survive indefinitely,
commonly referred to as the \emph{$Q$-process}.
\end{proof}

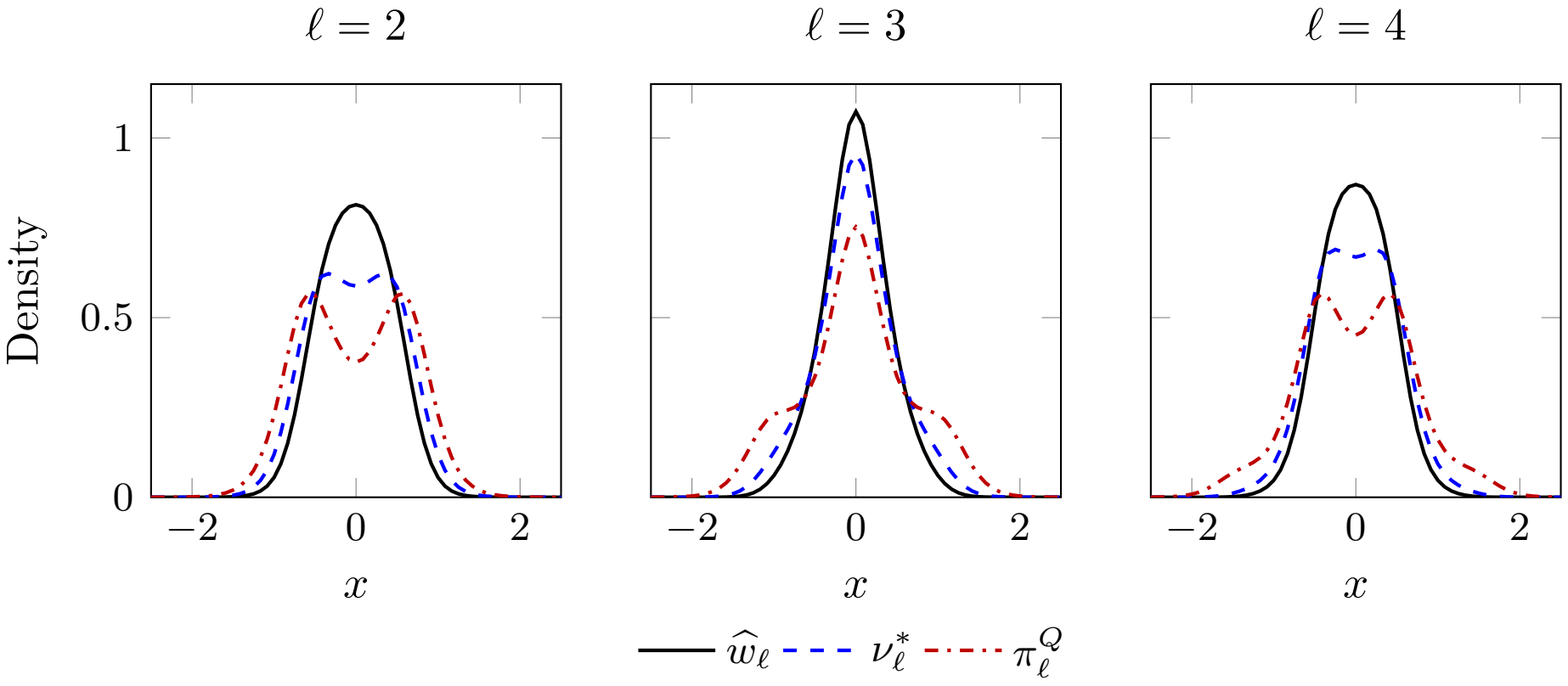
\begin{figure}[htbp]
\centering
\begin{tikzpicture}[
    declare function={
        Wone(\x)=\x^2+1/2;
        Wtwo(\x)=\x^4+3/4;
        Wthree(\x)=\x^6-3/2*\x^4+9/4*\x^2+9/8;
        Wfour(\x)=\x^8-4*\x^6+15/2*\x^4+45/16;
    }]
\begin{groupplot}[
    group style={
        group size=3 by 1,
        horizontal sep=7mm,
        ylabels at=edge left,
        yticklabels at=edge left
    },
    width=0.31\textwidth,
    height=4.8cm,
    domain=-2.5:2.5,
    samples=61,
    xmin=-2.5,xmax=2.5,
    ymin=0,ymax=1.15,
    xtick={-2,0,2},
    ytick={0,0.5,1},
    xlabel={$x$},
    ylabel={Density},
    tick label style={font=\footnotesize},
    title style={font=\small},
    label style={font=\small},
    legend style={
        at={(0.5,-0.27)},
        anchor=north,
        legend columns=3,
        draw=none,
        font=\footnotesize
    },
    every axis plot/.append style={thick,no marks}
]


\nextgroupplot[title={$\ell=2$}]

\addplot[black,solid]
{exp(-x^2)/(2.1834017614*Wtwo(x)^2)};

\addplot[blue,dashed]
{exp(-x^2)*Wone(x)/(1.5122405306*Wtwo(x)^2)};

\addplot[red!75!black,dashdotted]
{exp(-x^2)*Wone(x)^2/(1.1816359006*Wtwo(x)^2)};


\nextgroupplot[title={$\ell=3$}]

\addplot[black,solid]
{exp(-x^2)/(0.7360896470*Wthree(x)^2)};
\addlegendentry{$\widehat w_\ell$}

\addplot[blue,dashed]
{exp(-x^2)*Wtwo(x)/(0.6197372770*Wthree(x)^2)};
\addlegendentry{$\nu_\ell^*$}

\addplot[red!75!black,dashdotted]
{exp(-x^2)*Wtwo(x)^2/(0.5908179503*Wthree(x)^2)};
\addlegendentry{$\pi_\ell^Q$}


\nextgroupplot[title={$\ell=4$}]

\addplot[black,solid]
{exp(-x^2)/(0.1452420032*Wfour(x)^2)};

\addplot[blue,dashed]
{exp(-x^2)*Wthree(x)/(0.2127236719*Wfour(x)^2)};

\addplot[red!75!black,dashdotted]
{exp(-x^2)*Wthree(x)^2/(0.3544907702*Wfour(x)^2)};

\end{groupplot}
\end{tikzpicture}
\caption{Stationary density of the diffusion before killing
$\widehat w_\ell$ (solid black), principal quasi-stationary
density $\nu_\ell^*$ (dashed blue), and stationary density
of the $Q$-process $\pi_\ell^Q$ (dash-dotted red), for
$\ell=2,3,4$.}
\label{fig:three-densities}
\end{figure}

\begin{remark}
It is worth distinguishing the three probability densities
\begin{equation*}
\widehat w_\ell(x)=\frac{w_\ell(x)}{\langle 1,1\rangle_w},\quad
\nu_\ell^*(x)=\frac{g_\ell(x)w_\ell(x)}{\langle g_\ell,1\rangle_w},
\quad
\pi_\ell^Q(x)=\frac{g_\ell^2(x)w_\ell(x)}{\|g_\ell\|_w^2}.
\end{equation*}
They correspond, respectively, to the stationary distribution
of the diffusion before killing, the principal quasi-stationary
distribution of the killed diffusion, and the stationary
distribution of the $Q$-process. These three distributions
are distinct for $\ell\geq2$. Figure \ref{fig:three-densities} illustrates these densities
for $\ell=2,3,4$. Notice how conditioning on survival
redistributes the probability mass away from the origin.
In particular, for $\ell=2,4$, both the principal quasi-stationary
density and the stationary density of the $Q$-process exhibit
a local minimum at the origin, where the killing rate is maximal
(for even $\ell$, $0$ is a zero of $H_{\ell+1}$; see
Theorem~\ref{thm:extrema}), in contrast to the stationary
density of the diffusion before killing. This illustrates how
conditioning on survival may qualitatively change the
equilibrium behavior of the underlying diffusion.
\end{remark}

\section{Classification of quasi-stationary distributions}
\label{sec:qsd}

Proposition \ref{prop:attraction} identifies the quasi-stationary
distribution associated with the ground state of $-\calA_\ell$
in $L^2_{w_\ell}(\RR)$. However, the convergence established
there does not imply uniqueness of the quasi-stationary
distribution. Indeed, the eigenmeasure condition
$\nu T_t=\e^{-\beta t}\nu$ only requires $\nu$ to be a probability
measure, and its density relative to $w_\ell(x)\dd x$ need not
belong to $L^2_{w_\ell}(\RR)$. Consequently, the discrete
$L^2$ spectrum does not necessarily describe all possible
quasi-stationary distributions.

Our aim in this section is to characterize all such distributions
by constructing positive solutions of the eigenvalue equation
$\calA_\ell G=-\beta G$ that are integrable with respect to
$w_\ell(x)\dd x$. Throughout this section we assume $\ell\geq2$,
so that
\begin{equation}\label{eq:intervaldiff}
0<-m_\ell<\alpha_\ell,\quad
\alpha_\ell+m_\ell=4(\ell-1).
\end{equation}
Recall that $-m_\ell$ is the limiting killing rate at infinity,
whereas $\alpha_\ell$ is the lowest eigenvalue of $-\calA_\ell$
in $L^2_{w_\ell}(\RR)$. As we shall see, these two quantities
determine the interval of admissible absorption rates.

\subsection{Positive solutions below the ground-state eigenvalue}

In order to construct quasi-stationary distributions with
absorption rate $\beta<\alpha_\ell$, we first need positive
solutions of $\calA_\ell G=-\beta G$. Unlike the exceptional
Hermite polynomials considered so far, these solutions are
not polynomials. Nevertheless, they can be obtained by applying
the same Darboux transformation to nonpolynomial solutions of
the classical Hermite differential equation. For $\lambda>0$, consider the function
\begin{equation}\label{eq:phi}
\Phi_\lambda(x)=\e^{x^2/2}D_{-\lambda}(-\sqrt2 x)=\frac{1}{\Gamma(\lambda)}
\int_0^\infty t^{\lambda-1}
\e^{\sqrt2 xt-t^2/2}\dd t,
\end{equation}
where $D_a$ denotes the \emph{parabolic cylinder function}
(see \cite[Eqs.~(12.2.5), (12.5.1)]{DLMF}).
The integral representation shows that $\Phi_\lambda$ is
strictly positive on $\RR$. Moreover, differentiating under
the integral sign and integrating by parts with respect to $t$,
we obtain
\begin{equation*}
\calL_{\rm OU}\Phi_\lambda
=\Phi_\lambda''-2x\Phi_\lambda'
=2\lambda\Phi_\lambda.
\end{equation*}
Thus, $\Phi_\lambda$ plays the role of a classical Hermite
eigenfunction with spectral parameter outside the polynomial
spectrum. In analogy with the construction of the exceptional Hermite polynomials, we introduce the functions
\begin{equation}\label{eq:G}
G_\lambda^+(x)=\Wr[H_\ell,H_{\ell+1},\Phi_\lambda](x),
\quad
G_\lambda^-(x)=G_\lambda^+(-x).
\end{equation}
The superscripts $+$ and $-$ distinguish two solutions with
different asymptotic behavior at the endpoints of the state space. To determine their differential equation, recall that the
Darboux--Crum transformation maps eigenfunctions of a
Schr\"odinger operator into eigenfunctions of its transformed
operator. In our setting, the transformation is generated by
the oscillator eigenfunctions $\e^{-x^2/2}H_\ell$ and
$\e^{-x^2/2}H_{\ell+1}$, whose Wronskian is
$\e^{-x^2}\Omega_\ell$. Consequently, Crum's formula
\cite{Crum} transforms the classical oscillator
$
-\partial_x^2+x^2-1
$
into the operator
$
-\partial_x^2+x^2+3-2q_\ell'.
$
More precisely, if
\begin{equation*}
Bf=\frac{\Wr[H_\ell,H_{\ell+1},f]}{\Omega_\ell},
\end{equation*}
then $\e^{-x^2/2}B\e^{x^2/2}$ intertwines these two
Schr\"odinger operators. Since the operator in
\eqref{eq:schrod} differs from the transformed oscillator
by the constant $\alpha_\ell$, conjugating back gives
\begin{equation}\label{eq:G-eig}
\calA_\ell G_\lambda^\pm
=-(\alpha_\ell-2\lambda)G_\lambda^\pm.
\end{equation}
Equivalently, by the ground-state transformation,
$G_\lambda^\pm/g_\ell$ satisfies
\begin{equation*}
\calL_\ell^Q\left(\frac{G_\lambda^\pm}{g_\ell}\right)
=2\lambda\frac{G_\lambda^\pm}{g_\ell},
\end{equation*}
in agreement with the fundamental solutions obtained in
\cite[Theorem~5]{KY26}.

The following lemma establishes the positivity and asymptotic
behavior of these solutions. Both properties will be essential
in determining which solutions give rise to probability densities.

\begin{lemma}\label{lem:positive}
For every $\lambda>0$, the functions $G_\lambda^+$ and
$G_\lambda^-$ \eqref{eq:G} are strictly positive and linearly independent.
Moreover, every nonzero nonnegative solution of
\eqref{eq:G-eig} is of the form
\begin{equation*}
G=aG_\lambda^++bG_\lambda^-,
\quad a,b\geq0,\quad a+b>0.
\end{equation*}
There exist positive constants $A_\lambda$ and $B_\lambda$
such that
\begin{equation}\label{eq:tailsG}
G_\lambda^+(x)\sim
A_\lambda\e^{x^2}x^{2\ell+\lambda+1},
\quad x\to+\infty,\qquad
G_\lambda^+(x)\sim
B_\lambda|x|^{2\ell-2-\lambda},
\quad x\to-\infty.
\end{equation}
The corresponding asymptotic formulas for $G_\lambda^-$
follow by reflection.
\end{lemma}

\begin{proof}
Expanding the Wronskian in \eqref{eq:G} along its last row
and using the differentiation formula for Hermite polynomials
gives
\begin{equation}\label{eq:Gexpand}
G_\lambda^+
=\Omega_\ell\Phi_\lambda''
-\Omega_\ell'\Phi_\lambda'
+4\ell(\ell+1)\Omega_{\ell-1}\Phi_\lambda.
\end{equation}
The standard asymptotic formulas for parabolic cylinder
functions (see \cite[Section 12.9]{DLMF}) yield
\begin{equation*}
\Phi_\lambda(x)\sim C_+\e^{x^2}x^{\lambda-1},
\quad x\to+\infty,\qquad
\Phi_\lambda(x)\sim C_-|x|^{-\lambda},
\quad x\to-\infty,
\end{equation*}
where $C_\pm>0$. These formulas can also be obtained
directly from the integral representation \eqref{eq:phi}:
the dominant contribution comes from a neighborhood of
$t=\sqrt2 x$ as $x\to+\infty$, and from a neighborhood
of $t=0$ as $x\to-\infty$. Differentiating the integral representation gives
$\Phi_\lambda^{(j)}(x)\sim(2x)^j\Phi_\lambda(x)$ as
$x\to+\infty$, for $j=1,2$. At $-\infty$, the derivatives
are asymptotic to the corresponding derivatives of
$C_-|x|^{-\lambda}$. Recall also that
\begin{equation*}
\Omega_\ell(x)\sim2^{2\ell+1}x^{2\ell},\quad
\Omega_{\ell-1}(x)\sim2^{2\ell-1}x^{2\ell-2}.
\end{equation*}
Substituting these formulas into \eqref{eq:Gexpand},
we see that the leading term at $+\infty$ comes from
$\Omega_\ell\Phi_\lambda''$. At $-\infty$, all three
terms contribute to the leading coefficient. After factoring
out $2^{2\ell+1}C_-|x|^{2\ell-2-\lambda}$, this coefficient is
\begin{equation*}
\lambda(\lambda+1)+2\ell\lambda+\ell(\ell+1)
=(\lambda+\ell)(\lambda+\ell+1)>0.
\end{equation*}
This proves \eqref{eq:tailsG}. To establish positivity on the whole real line, set
\begin{equation*}
v=\frac{G_\lambda^+}{g_\ell},\quad
\rho=g_\ell^2w_\ell.
\end{equation*}
Notice that $\rho$ is, up to normalization, the stationary
density of the $Q$-process. The equation satisfied by $v$
can therefore be written in divergence form as
$
(\rho v')'=2\lambda\rho v.
$
By the asymptotic formulas above, $v$ is positive for
sufficiently negative $x$, and $\rho v'\to0$ as $x\to-\infty$, since $v'=\mathcal O(|x|^{-\lambda-1})$ while $\rho$ decays as a Gaussian. Integrating the differential equation gives
\begin{equation*}
\rho(x)v'(x)
=2\lambda\int_{-\infty}^x\rho(y)v(y)\dd y.
\end{equation*}
As long as $v$ remains positive, the right-hand side is
strictly positive, and hence $v$ is increasing. Consequently,
$v$ cannot reach zero and must remain positive on $\RR$.
The positivity of $G_\lambda^-$ follows by reflection. Finally, \eqref{eq:tailsG} shows that $G_\lambda^+$ dominates
$G_\lambda^-$ at $+\infty$, whereas $G_\lambda^-$ dominates
$G_\lambda^+$ at $-\infty$. In particular, they are linearly
independent and form a fundamental system of solutions of
\eqref{eq:G-eig}. If $aG_\lambda^++bG_\lambda^-$ is
nonnegative on $\RR$, its behavior at $+\infty$ forces
$a\geq0$, while its behavior at $-\infty$ forces $b\geq0$.
The converse follows immediately from positivity.
\end{proof}

\subsection{From positive eigenfunctions to quasi-stationary laws}

By the symmetry of $\calA_\ell$ with respect to
$w_\ell(x)\dd x$, a positive solution of the eigenvalue
equation $\calA_\ell G=-\beta G$ naturally suggests a
candidate for a quasi-stationary density proportional to
$G w_\ell$. This characterization in terms of positive
integrable solutions of the adjoint eigenvalue equation
is well known in the theory of killed diffusions;
see \cite{CMS,SE,KS} and \cite[Proposition~3.2]{ZH}
for related results. However, since $G$ need not belong
to $L^2_{w_\ell}(\RR)$, the differential equation alone
does not immediately imply the corresponding eigenmeasure
identity for the semigroup. For completeness, we establish
this connection in our setting in the following lemma.

\begin{lemma}\label{lem:qsdcriterion}
A probability measure $\nu$ is quasi-stationary with absorption
rate $\beta$ if and only if it has density
\begin{equation*}
\nu(x)=\frac{G(x)w_\ell(x)}
{\displaystyle\int_{\RR}G(y)w_\ell(y)\dd y},
\end{equation*}
where $G$ is a strictly positive solution of
\begin{equation*}
\calA_\ell G=-\beta G,\quad
G\in L^1_{w_\ell}(\RR).
\end{equation*}
\end{lemma}

\begin{proof}
Suppose first that $\nu$ is quasi-stationary, so that
$\nu T_t=\e^{-\beta t}\nu$. By the strict positivity of the
transition density, $\nu$ admits a positive density, which
we write as $G w_\ell$. Differentiating the eigenmeasure identity at $t=0$ against $f\in C_c^\infty(\RR)$, which is legitimate by Dynkin's formula $T_tf-f=\int_0^tT_s\calA_\ell f\dd s$ and dominated convergence, gives
\begin{equation*}
\int_{\RR}(\calA_\ell f)G w_\ell\dd x
=-\beta\int_{\RR}fG w_\ell\dd x.
\end{equation*}
By symmetry, this is equivalent to
\begin{equation*}
(w_\ell G')'=(k_\ell-\beta)w_\ell G
\end{equation*}
in the distributional sense. Standard local regularity
for ordinary differential equations implies that $G$ is
a classical solution of $\calA_\ell G=-\beta G$.

Conversely, let $G$ be a positive integrable solution and
normalize $G w_\ell\dd x$ to a probability measure $\nu$.
By integration by parts,
\begin{equation}\label{eq:weakeigenmeasure}
\nu(\calA_\ell f)=-\beta\nu(f),
\quad f\in C_c^\infty(\RR).
\end{equation}
To extend this identity to the semigroup, let
$u(t,x)=T_t f(x)$ and choose smooth cutoff functions $\chi_R$
equal to one on $[-R,R]$, supported on $[-2R,2R]$, and
satisfying $\chi_R'=\mathcal O(R^{-1})$ and $\chi_R''=\mathcal O(R^{-2})$.
Applying \eqref{eq:weakeigenmeasure} to $\chi_R u$ and
using the backward equation $\partial_t u=\calA_\ell u$,
we obtain
\begin{equation*}
\frac{\mathrm d}{\mathrm dt}\nu(\chi_R u)
=-\beta\nu(\chi_R u)-\nu\left(2\chi_R'u_x+
\left(\chi_R''-2(x+q_\ell)\chi_R'\right)u\right).
\end{equation*}
Clearly $|u|\leq\|f\|_\infty$. Since the drift and killing rate have
bounded derivatives, the derivative of the stochastic flow,
$\partial_xX_t^x=\exp(-2\int_0^t(1+q_\ell'(X_s^x))\dd s)$, is bounded on bounded time intervals, and differentiating the Feynman--Kac formula shows that so is $u_x$. Moreover, the drift has at most linear growth. Thus the error terms are uniformly bounded and supported
on $R\leq |x|\leq 2R$. Integrating in time and letting
$R\to\infty$, dominated convergence yields
\begin{equation*}
\nu(T_t f)=\nu(f)-\beta\int_0^t\nu(T_s f)\dd s.
\end{equation*}
Consequently, $\nu(T_t f)=\e^{-\beta t}\nu(f)$.
Since this identity holds for every $f\in C_c^\infty(\RR)$,
we conclude that $\nu T_t=\e^{-\beta t}\nu$, proving
quasi-stationarity.
\end{proof}

We are now in a position to classify all quasi-stationary distributions. The preceding lemma reduces the probabilistic
problem to finding positive solutions of a second-order
differential equation and determining their integrability
with respect to $w_\ell(x)\dd x$.

\begin{theorem}\label{thm:qsd}
For $\ell\geq2$, the set of absorption rates of all
quasi-stationary distributions of the killed diffusion is
\begin{equation}\label{eq:beta-interval}
(-m_\ell,\alpha_\ell]
=(8\xi_{\ell+1}^2-4\ell,\,8\xi_{\ell+1}^2-4],
\end{equation}
where $\xi_{\ell+1}$ is the largest zero of the Hermite polynomial $H_{\ell+1}$. At $\beta=\alpha_\ell$ there is exactly one quasi-stationary
distribution, namely the principal quasi-stationary
distribution \eqref{eq:principalQSD}. For each $-m_\ell<\beta<\alpha_\ell$, set
\begin{equation*}
\lambda=\frac{\alpha_\ell-\beta}{2},
\quad 0<\lambda<2(\ell-1).
\end{equation*}
Then all quasi-stationary distributions with absorption
rate $\beta$ have densities of the form
\begin{equation}\label{eq:QSDfamily}
\nu_{\beta,\theta}(x)=
\frac{w_\ell(x)
\left[\theta G_\lambda^+(x)
+(1-\theta)G_\lambda^-(x)\right]}
{Z_{\ell,\lambda}},
\quad 0\leq\theta\leq1,
\end{equation}
where
\begin{equation*}
Z_{\ell,\lambda}
=\int_{\RR}G_\lambda^+(x)w_\ell(x)\dd x
=\int_{\RR}G_\lambda^-(x)w_\ell(x)\dd x.
\end{equation*}
In particular, for each admissible absorption rate
$\beta<\alpha_\ell$, there is exactly one symmetric
quasi-stationary distribution, corresponding to $\theta=1/2$.
\end{theorem}

\begin{proof}
We distinguish three cases according to the position of
$\beta$ relative to the ground-state eigenvalue $\alpha_\ell$.
\begin{itemize}
\item If $\beta>\alpha_\ell$, assume that there exists
a positive solution $G$ satisfying the conditions of
Lemma \ref{lem:qsdcriterion}. By the ground-state
transformation, the function $v=G/g_\ell>0$ satisfies
\begin{equation*}
-\calL_\ell^Qv=(\beta-\alpha_\ell)v.
\end{equation*}
Writing again $\rho=g_\ell^2w_\ell$, this equation becomes
\begin{equation*}
-(\rho v')'=(\beta-\alpha_\ell)\rho v.
\end{equation*}
Multiplying by $f^2/v$, where $f\in C_c^\infty(\RR)$,
integrating by parts and completing the square yields
the ground-state identity
\begin{equation*}
\int_{\RR}(f')^2\rho\dd x
-(\beta-\alpha_\ell)\int_{\RR}f^2\rho\dd x=\int_{\RR}v^2
\left((f/v)'\right)^2\rho\dd x\geq0.
\end{equation*}
Taking $f=\chi_R$, with the cutoff functions introduced
in the proof of Lemma \ref{lem:qsdcriterion}, we obtain
\begin{equation*}
(\beta-\alpha_\ell)\int_{\RR}\chi_R^2\rho\dd x
\leq\frac{C^2}{R^2}\int_{\RR}\rho\dd x.
\end{equation*}
Since $\rho$ is integrable, letting $R\to\infty$ gives
$\beta\leq\alpha_\ell$, a contradiction. Thus, no
quasi-stationary distribution can have an absorption
rate larger than $\alpha_\ell$.
\item 
If $\beta=\alpha_\ell$, the equation for $v$ reduces to
$(\rho v')'=0$, whose general solution is
\begin{equation*}
v(x)=a+b\int_0^x\frac{\dd y}{\rho(y)}.
\end{equation*}
Since $\rho$ decays at both endpoints as a Gaussian times
a power of $|x|$, the integral diverges to $+\infty$ as
$x\to+\infty$ and to $-\infty$ as $x\to-\infty$.
Consequently, positivity of $v$ on the whole real line
forces $b=0$. Hence $G$ is proportional to $g_\ell$,
giving precisely the principal quasi-stationary distribution
\eqref{eq:principalQSD}.

\item If $\beta<\alpha_\ell$, let us set
$\lambda=(\alpha_\ell-\beta)/2>0$. By
Lemma \ref{lem:positive}, every positive solution of
$\calA_\ell G=-\beta G$ is a nonnegative linear
combination of $G_\lambda^+$ and $G_\lambda^-$. It remains to determine when these solutions are integrable
with respect to $w_\ell(x)\dd x$. Since
\begin{equation*}
w_\ell(x)=\frac{\e^{-x^2}}{\Omega_\ell^2(x)}
\sim 2^{-4\ell-2}\e^{-x^2}|x|^{-4\ell},\quad |x|\to\infty,
\end{equation*}
the asymptotic formulas
\eqref{eq:tailsG} give
\begin{equation}\label{eq:integrability}
w_\ell(x)G_\lambda^+(x)
\sim A x^{\lambda-2\ell+1},
\quad x\to+\infty,
\end{equation}
for some positive constant $A$. At the opposite endpoint,
\begin{equation*}
w_\ell(x)G_\lambda^+(x)
\sim B\e^{-x^2}|x|^{-2\ell-2-\lambda},
\quad x\to-\infty,
\end{equation*}
with $B>0$. Thus, integrability at $-\infty$ is automatic,
whereas integrability at $+\infty$ requires $ \lambda-2\ell+1<-1,$ or equivalently $\lambda<2(\ell-1)$. The same condition holds for $G_\lambda^-$ by reflection. Since the coefficients of a positive linear combination are nonnegative, nonintegrable tails cannot cancel. Using \eqref{eq:intervaldiff}, the integrability condition
can be rewritten as
\begin{equation*}
\lambda<2(\ell-1)
\quad\Longleftrightarrow\quad
\beta>\alpha_\ell-4(\ell-1)=-m_\ell.
\end{equation*}
At $\beta=-m_\ell$, the corresponding integral diverges
logarithmically, which explains why the left endpoint
of \eqref{eq:beta-interval} is excluded. Lemma \ref{lem:qsdcriterion} now gives the complete family
of quasi-stationary distributions in \eqref{eq:QSDfamily}.
The normalization constants coincide because $w_\ell$ is
even and $G_\lambda^-(x)=G_\lambda^+(-x)$. Finally,
reflection transforms $\nu_{\beta,\theta}$ into
$\nu_{\beta,1-\theta}$, and the linear independence of
$G_\lambda^+$ and $G_\lambda^-$ implies that symmetry
holds if and only if $\theta=1/2$.
\end{itemize}
\end{proof}

Theorem~\ref{thm:qsd} shows that the existence of a discrete $L^2$ spectrum and a distinguished ground state does not imply uniqueness of the quasi-stationary distribution.
Nonuniqueness is a phenomenon also encountered in Brownian
motion with drift and the Ornstein--Uhlenbeck process
absorbed at the origin \cite{Mandl,MSM,LSM}.
For certain classes of absorbed diffusions, uniqueness
is closely related to the process coming down from infinity,
that is, to infinity being an entrance boundary
\cite{CCLMMS,Littin}. In our setting, both endpoints
are natural boundaries. The structure of the set of
absorption rates is consistent with the general theory
\cite{SE,KS}; the distinctive feature of our model is
that both endpoints of the interval of admissible
absorption rates and all the corresponding quasi-stationary densities are obtained explicitly.

\begin{corollary}\label{cor:tails}
For $-m_\ell<\beta<\alpha_\ell$, every quasi-stationary
density in \eqref{eq:QSDfamily} has an algebraic tail
of the form
\begin{equation*}
\nu_{\beta,\theta}(x)
\sim C|x|^{-1-(\beta+m_\ell)/2},
\end{equation*}
with $C>0$, at least at one endpoint. If $0<\theta<1$,
both tails are algebraic, whereas for $\theta=0$ or
$\theta=1$ the opposite tail decays as a Gaussian times
a power of $|x|$. In particular, for $p\geq0$,
\begin{equation}\label{eq:moment}
\int_{\RR}|x|^p\nu_{\beta,\theta}(x)\dd x<\infty
\quad\Longleftrightarrow\quad
p<\frac{\beta+m_\ell}{2}.
\end{equation}
The principal quasi-stationary distribution has moments
of all orders and is the only quasi-stationary distribution
with a finite absolute moment of order $2\ell-2$.
\end{corollary}

\begin{proof}
Using $\lambda=(\alpha_\ell-\beta)/2$ and
\eqref{eq:intervaldiff}, the exponent in
\eqref{eq:integrability} becomes
\begin{equation*}
\lambda-2\ell+1=-1-\frac{\beta+m_\ell}{2}.
\end{equation*}
The moment condition \eqref{eq:moment} follows by integrating
the corresponding power of $|x|$ at infinity.
Moreover, since $\beta<\alpha_\ell$,
\begin{equation*}
\frac{\beta+m_\ell}{2}
<\frac{\alpha_\ell+m_\ell}{2}=2\ell-2.
\end{equation*}
Thus, none of these distributions has a finite absolute
moment of order $2\ell-2$. In contrast, the principal
density \eqref{eq:principalQSD} has Gaussian decay
multiplied by a rational factor, and therefore possesses moments of all orders.
\end{proof}

\begin{corollary}\label{cor:rational}
For every $\ell\geq2$, the symmetric quasi-stationary distribution with
absorption rate $\beta=\alpha_\ell-2$ is the rational density
\begin{equation*}
\nu_{\alpha_\ell-2,1/2}(x)=\frac{1}{Z}\,\frac{\Omega_{\ell+1}(x)}{\Omega_\ell^2(x)},
\end{equation*}
with tails of order $|x|^{2-2\ell}$.
\end{corollary}
\begin{proof}
By \eqref{eq:phi}, $\Phi_1(x)+\Phi_1(-x)=\sqrt{2\pi}\,\e^{x^2}$. By the
linearity of the Wronskian in its last entry,
$G_1^++G_1^-=\sqrt{2\pi}\,\Wr[H_\ell,H_{\ell+1},\e^{x^2}]$, and
$\Wr[H_\ell,H_{\ell+1},\e^{x^2}]=\e^{x^2}\Omega_{\ell+1}$ follows from
$\Wr[\e^{x^2}f_1,\e^{x^2}f_2,\e^{x^2}]=\e^{3x^2}\Wr[f_1',f_2']$ with
$f_1=\e^{-x^2}H_\ell$, $f_2=\e^{-x^2}H_{\ell+1}$ and
$(\e^{-x^2}H_n)'=-\e^{-x^2}H_{n+1}$.
\end{proof}

\begin{remark}
Under any quasi-stationary distribution $\nu$ with absorption
rate $\beta$, the killing time is exponentially distributed
with mean $1/\beta$. Since $k_\ell$ is bounded, differentiating
the identity $\nu(T_t1)=\e^{-\beta t}$ at $t=0$ yields
\begin{equation*}
\beta=\int_{\RR}k_\ell(x)\nu(\dd x)
=-m_\ell+\int_{\RR}h_{0,\ell}(x)\nu(\dd x).
\end{equation*}
Thus, the absorption rate of a quasi-stationary distribution
is precisely the average killing rate under that distribution.
In particular, the principal quasi-stationary distribution
has the largest absorption rate, and therefore the shortest
mean lifetime, among all quasi-stationary distributions.
Nevertheless, by Proposition~\ref{prop:attraction}, the
principal quasi-stationary distribution is the one selected
in the long-time limit when the process starts from any
fixed point, or more generally from an initial distribution
with finite absolute moment of order $2\ell-2$. The remaining
quasi-stationary distributions have heavier tails, and their
densities relative to $w_\ell(x)\dd x$ do not belong to
$L^2_{w_\ell}(\RR)$. This explains why they are not detected
by the discrete spectral representation \eqref{eq:spectral}.
Corollary~\ref{cor:tails} also shows that the moment exponent
in condition \eqref{eq:attractioncondition} is optimal:
for every $0\leq p<2\ell-2$, there exist nonprincipal
quasi-stationary distributions with finite absolute moment
of order $p$ (by taking $\beta$ sufficiently close to
$\alpha_\ell$), which are not attracted to $\nu_\ell^*$.
Finally, adding a constant $d\geq0$ to the killing rate
$k_\ell$ amounts to multiplying the killed semigroup by $\e^{-dt}$. Probabilistically, this corresponds to introducing an additional independent exponential killing clock of rate $d$ when $d>0$. Such a modification leaves all conditional
distributions given survival unchanged. In particular,
it preserves every quasi-stationary distribution and the
$Q$-process, while translating the interval of absorption
rates to $(-m_\ell+d,\alpha_\ell+d]$.
\end{remark}

\begin{example}
Consider the first nontrivial case $\ell=2$, corresponding to
$F=\{2,3\}$ (see Example \ref{Ex32}). By Theorem~\ref{thm:qsd}, the admissible absorption
rates are $\beta\in(4,8]$. Since $g_2=\Omega_1=8x^2+4$, the
principal quasi-stationary density \eqref{eq:principalQSD} is given by
\begin{equation}\label{eq:qsdprincipal2}
\nu_2^*(x)=\frac{1}{Z_0}
\frac{\e^{-x^2}(2x^2+1)}{(4x^4+3)^2},
\end{equation}
where $Z_0\simeq0.189030$ is the normalization constant.
The corresponding mean lifetime is $1/8$. For each $\beta\in(4,8)$, there is a one-parameter family of
additional quasi-stationary distributions given by
\eqref{eq:QSDfamily}, with $\lambda=(8-\beta)/2$.
By Corollary~\ref{cor:tails}, their absolute moments of order
$p\geq0$ are finite if and only if $p<(\beta-4)/2$.
In particular, none of these distributions has a finite second
moment, whereas the principal law has moments of all orders. An explicit example is obtained by taking $\lambda=1$
(equivalently, $\beta=6$) and $\theta=1/2$. By
Corollary~\ref{cor:rational}, since
$\Omega_3=16(8x^6-12x^4+18x^2+9)$, we obtain
\begin{equation}\label{eq:qsdheavy2}
\nu_{6,1/2}(x)=\frac{1}{Z_1}
\frac{8x^6-12x^4+18x^2+9}{(4x^4+3)^2},
\end{equation}
where
\begin{equation*}
Z_1=\frac{\pi}{4}\left(3^{1/4}+3^{3/4}\right).
\end{equation*}
In particular,
\begin{equation*}
\nu_{6,1/2}(x)\sim\frac{1}{2Z_1x^2},
\quad |x|\to\infty.
\end{equation*}
Its mean lifetime is $1/6$, although its first absolute
moment is infinite. Figure~\ref{fig:qsdcomparison} compares the principal quasi-stationary density \eqref{eq:qsdprincipal2} with
the heavy-tailed density \eqref{eq:qsdheavy2}, illustrating
how the same killed diffusion admits quasi-stationary laws
with markedly different tail behavior and absorption rates.
\begin{figure}[htbp]
\centering
\begin{tikzpicture}

\pgfmathdeclarefunction{principalqsd}{1}{%
  \pgfmathparse{
    exp(-#1^2)*(2*#1^2+1)/
    (0.189030066323485*(4*#1^4+3)^2)
  }%
}

\pgfmathdeclarefunction{heavyqsd}{1}{%
  \pgfmathparse{
    (8*#1^6-12*#1^4+18*#1^2+9)/
    (2.823962768651797*(4*#1^4+3)^2)
  }%
}

\begin{groupplot}[
  group style={group size=2 by 1,horizontal sep=1.6cm},
  width=0.46\textwidth,
  height=5.8cm,
  axis lines=left,
  grid=major,
  grid style={gray!15},
  samples=250,
  xlabel={$x$},
  tick label style={font=\small},
  label style={font=\small},
  title style={font=\small},
  legend style={
    font=\footnotesize,
    draw=none,
    fill=none
  }
]

\nextgroupplot[
  xmin=-4,xmax=4,
  ymin=0,ymax=0.7,
  domain=-4:4,
  ylabel={Density},
  title={(a) Quasi-stationary densities},
  legend pos=north east
]

\addplot[blue!65!black,thick]{principalqsd(x)};
\addlegendentry{$\beta=8$}

\addplot[red!65!black,thick]{heavyqsd(x)};
\addlegendentry{$\beta=6$}

\nextgroupplot[
  xmin=1,xmax=5,
  ymin=1e-16,ymax=1,
  domain=1:5,
  ymode=log,
  log basis y=10,
  ylabel={Density},
  title={(b) Tail behavior},
  legend pos=south west
]

\addplot[blue!65!black,thick]{principalqsd(x)};
\addlegendentry{$\beta=8$}

\addplot[red!65!black,thick]{heavyqsd(x)};
\addlegendentry{$\beta=6$}

\addplot[gray,dashed,thick]
  {1/(2*2.823962768651797*x^2)};
\addlegendentry{$(2Z_1x^2)^{-1}$}

\end{groupplot}
\end{tikzpicture}
\caption{Quasi-stationary densities for $F=\{2,3\}$.
The principal density ($\beta=8$) has Gaussian decay,
whereas the symmetric density corresponding to
$\lambda=1$ ($\beta=6$) has algebraic decay.
The logarithmic scale in the right panel highlights
the difference between their tail behavior.}
\label{fig:qsdcomparison}
\end{figure}
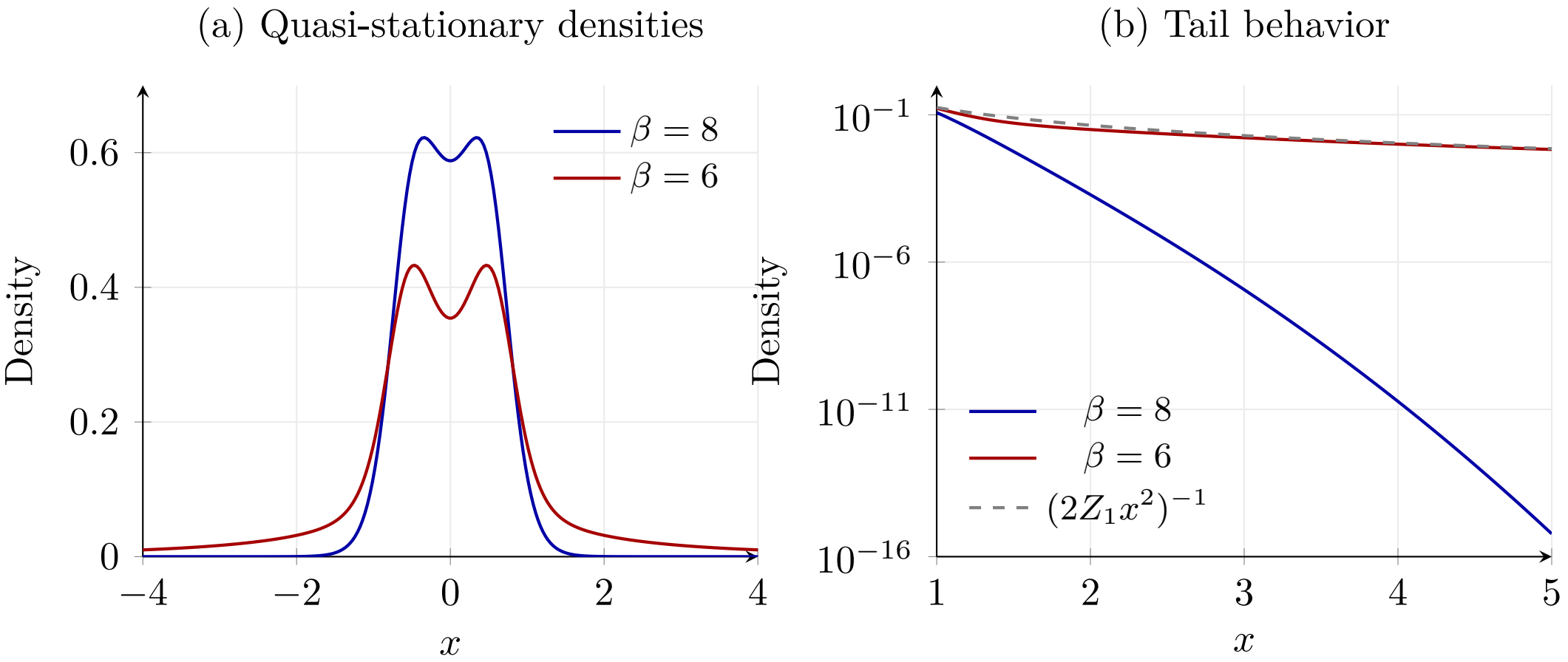

Finally, as a complement to Theorem~\ref{thm:qsd}, Table~\ref{tab:rates} displays the endpoints of the interval of admissible absorption rates for several values of $\ell$.

\begin{table}[htbp]
\centering
\begin{tabular}{ccccc}
\toprule
$\ell$ & $\xi_{\ell+1}$ & $-m_\ell$
& $\alpha_\ell$ & $\alpha_\ell+m_\ell$\\
\midrule
2   & 1.224745  & 4.000000    & 8.000000    & 4\\
3   & 1.650680  & 9.797959    & 17.797959   & 8\\
4   & 2.020183  & 16.649111   & 28.649111   & 12\\
5   & 2.350605  & 24.202750   & 40.202750   & 16\\
10  & 3.668471  & 67.661427   & 103.661427  & 36\\
50  & 9.284353  & 489.593680  & 685.593680  & 196\\
100 & 13.478147 & 1053.283468 & 1449.283468 & 396\\
\bottomrule
\end{tabular}
\medskip
\caption{Largest Hermite zeros, optimal killing shifts,
and endpoints and lengths of the intervals
$(-m_\ell,\alpha_\ell]$ of admissible
quasi-stationary absorption rates.}
\label{tab:rates}
\end{table}

\end{example}

\section{Conclusions and further problems}

The case of exceptional Hermite polynomials generated by
two consecutive indices provides an explicitly solvable
model of a rational Ornstein--Uhlenbeck diffusion with
killing. The representation of the zeroth-order coefficient
as a Rayleigh quotient establishes a direct connection
between the zeros of classical Hermite polynomials and
the optimal killing rate of the diffusion. As in other classical examples, this model combines a discrete $L^2$ spectrum with a continuum of quasi-stationary absorption rates, here with both endpoints given explicitly in terms of the largest zero of $H_{\ell+1}$. Although the principal quasi-stationary distribution attracts all fixed initial points, the killed diffusion also admits infinitely many quasi-stationary distributions with algebraic tails.
Their explicit representation in terms of Wronskians and
parabolic cylinder functions makes it possible to describe
precisely their absorption rates, tail behavior and moment
conditions. Moreover, the ground-state transformation
provides a probabilistic interpretation of the associated
conservative rational Ornstein--Uhlenbeck diffusion as
the $Q$-process.

Several natural problems remain open. The first is to extend
the determination of optimal killing rates to more general
admissible sets, starting with consecutive even blocks
\begin{equation*}
F=\{\ell,\ell+1,\ldots,\ell+2r-1\},
\quad r\geq2,
\end{equation*}
where the confluent Christoffel--Darboux formula used here should be replaced by Karlin--Szeg\H{o} type representations of Wronskians of consecutive orthogonal polynomials \cite{KarlinSzego}. The second is to characterize the domains of attraction of the nonprincipal quasi-stationary distributions, particularly for initial distributions with regularly varying tails.
It would also be of interest to investigate analogous
questions for exceptional Laguerre and Jacobi diffusions,
where the behavior at the boundaries of the state space
introduces additional difficulties.

\section*{Acknowledgments}
This work was partially supported by research project PID2024-155133NB-I00 funded by MICIU/AEI, Spain, and PIUAH25/CC-006, funded by the Universidad de Alcal\'a, Spain.

\section*{Statement on the use of AI tools}
The author used AI-based tools to assist in checking computations and consistency, and in editing the text and the \LaTeX{} source. All content was reviewed and verified by the author, who takes full responsibility for it.
%
%
%
%

\end{document}